\documentclass[11pt,reqno,oneside]{amsart}
\usepackage[letterpaper,hmargin=1in,vmargin=.93in,headsep=14pt]{geometry}
\usepackage{amssymb,tikz}
\makeatletter
\renewcommand{\subsection}{\@startsection{subsection}{2}{\z@}%
  {-2.5ex plus -.6ex minus -.2ex}{.8ex plus .2ex}%
  {\normalfont\normalsize\bfseries}}
\makeatother
\usepackage[hidelinks]{hyperref}

\newtheorem{theorem}{Theorem}
\newtheorem{lemma}{Lemma}
\theoremstyle{remark}
\newtheorem*{remark}{Remark}
\newcommand{\D}{\mathbb D}
\newcommand{\R}{\mathbb R}
\newcommand{\dd}{\,\mathrm d}
\let\textdotlessi\i
\renewcommand{\i}{\ifmmode\mathrm{i}\else\textdotlessi\fi}
\newcommand{\eps}{\varepsilon}
\renewcommand{\Re}{\operatorname{Re}}
\renewcommand{\Im}{\operatorname{Im}}
\title[Local and global lens rigidity and tensor tomography]
{Local and global lens rigidity and\\
tensor tomography on Riemannian surfaces}
\author{Plamen Stefanov}
\address{Department of Mathematics, Purdue University, West Lafayette, IN 47907, USA}
\date{}

\begin{document}
\begin{abstract}
We prove local boundary rigidity and global lens rigidity for smooth Riemannian surfaces. Near a strictly convex boundary point $p$, the boundary distance function known near $(p,p)$ determines the metric up to a diffeomorphism fixing the boundary near $p$. No closeness assumption on the metrics is needed. In the local proof, we first show that geodesics passing through a common point for one metric correspond to geodesics passing through a common point for the other. Equality of the travel times to these points then follows by differentiation.

By continuation along families of geodesics, we prove that the scattering relation and the induced boundary metric determine a compact nontrapping surface with strictly convex boundary up to a boundary-fixing isometry, even in the presence of conjugate points.

We also prove local and global injectivity of the geodesic X-ray transform on functions and solenoidal injectivity on symmetric tensors of arbitrary order. The local results hold for $L^1$ functions and tensors. Both the linear and the nonlinear proofs use first integrals of the geodesic flow with only nonnegative angular Fourier modes. We also obtain partial data results allowing trapping.
\end{abstract}
\maketitle

\section{Introduction}
We prove local and global rigidity results for smooth Riemannian surfaces. Our main local result states that the boundary distance function known near $(p,p)$ determines the metric near a strictly convex boundary point $p$ up to a diffeomorphism fixing the boundary near $p$ (Theorem~\ref{thm:rigidity}). We impose no assumptions on the geometry away from $p$. The two metrics need not be close.

This is the two-dimensional counterpart of the local boundary rigidity theorem of the author, Uhlmann and Vasy \cite{SUV_anisotropic}. The proof in dimensions $n\ge3$ relies on ellipticity of the linearized problem, which fails in dimension two for the local data considered here.

By continuation along families of geodesics, we obtain global scattering rigidity, and hence lens rigidity, for compact nontrapping surfaces with strictly convex boundary, allowing conjugate points. More precisely, the induced boundary metric and the scattering relation determine the surface up to a boundary-fixing isometry (Theorem~\ref{thm:globalrigidity}).

The boundary rigidity problem asks whether the distances between boundary points determine the metric up to a boundary-fixing diffeomorphism. Michel \cite{Michel} conjectured that simple manifolds are boundary rigid. On surfaces, Mukhometov \cite{Mu77,Mu2} proved rigidity within a fixed conformal class. Croke \cite{Croke90} and Otal \cite{Otal} obtained rigidity results for surfaces of nonpositive and negative curvature, respectively. Pestov and Uhlmann \cite{PestovU} proved the conjecture for all simple surfaces. Their theorem also follows from our Theorem~\ref{thm:globalrigidity} since on a simple surface,  the boundary distance function determines the scattering relation.

For oriented surfaces with strictly convex boundary, Guillarmou \cite[Theorem~4]{Colin14} showed that, in the absence of conjugate points and with a hyperbolic trapped set, the scattering relation and the induced boundary metric determine the conformal class up to a boundary-fixing diffeomorphism. In Theorem~\ref{thm:globalrigidity}, we allow conjugate points and assume nontrapping. For results on boundary and lens rigidity in higher dimensions, see, e.g., \cite{SU-JAMS,Burago-Ivanov,SUV_anisotropic}.

We also solve the corresponding linear problem. Let $X_g f(\gamma)$ denote the integral of $f$ along the geodesic $\gamma$. We prove that $X_g f$ known for short geodesics with both endpoints near $p$ determines an $L^1$ function $f$ near $p$. For $L^1$ symmetric tensors of arbitrary order we obtain uniqueness up to potential tensors (Theorems~\ref{thm:local} and~\ref{thm:tensors}). These are the two-dimensional uniqueness counterparts of the results of Uhlmann and Vasy \cite{UV:local} for functions and of the author, Uhlmann and Vasy \cite{SUV-tensors} for tensors of orders one and two in dimensions $n\ge3$. In dimension two, some covectors in the region covered by the observed geodesics are conormal to none of them. The resulting loss of ellipticity prevents a direct application of the method of \cite{UV:local} to surfaces.

By continuation, we obtain global injectivity on $L^1$ functions and solenoidal injectivity on smooth symmetric tensors of arbitrary order on nontrapping surfaces with strictly convex boundary, allowing conjugate points (Theorem~\ref{thm:continuation}).

With full data on simple surfaces, Mukhometov \cite{Mu77} proved injectivity on functions. The case of symmetric $2$-tensors is the linearization of the boundary rigidity problem. Pestov and Sharafutdinov \cite{PestovSh} proved solenoidal injectivity for tensors of all orders in negative curvature. On general simple surfaces, Sharafutdinov \cite{Sh-2D} proved solenoidal injectivity for $2$-tensors, and Paternain, Salo and Uhlmann \cite{PaternainSU_13} proved it for tensors of arbitrary order. In arbitrary dimensions, Guillarmou \cite[Theorem~3]{Colin14} proved injectivity on functions and solenoidal injectivity on one-forms for manifolds with strictly convex boundary, no conjugate points and a hyperbolic trapped set. Under the additional assumption of nonpositive sectional curvature, he proved solenoidal injectivity for symmetric tensors of all orders.

For the history of both problems with full data and further references, see the monograph of Sharafutdinov \cite{Sh-book} on tensor tomography and the book of Paternain, Salo and Uhlmann \cite[Chapters~4, 7, 10 and~11]{Gabriel_G_M_book} on both problems in dimension two. For the microlocal analysis of the geodesic X-ray transform, see the book of the author and Uhlmann \cite{SU-GSM256}.

While preparing this paper, we learned of the independent work of Paternain \cite{Paternain26,TT26}, who announces an AI-assisted solution of the linearized Michel conjecture in arbitrary dimension and tensor order. He also obtains local solenoidal injectivity near a strictly convex boundary point in all dimensions and global solenoidal injectivity on nontrapping surfaces with strictly convex boundary, allowing conjugate points. In dimension two, these results overlap with our local injectivity theorems for functions and symmetric tensors (Theorems~\ref{thm:local} and~\ref{thm:tensors}) and our global injectivity theorem for the linear problem (Theorem~\ref{thm:continuation}) for smooth functions and tensors. His approach relies on two local theorems concerning holomorphic extension in the fiber variables and unique continuation, for which Lean formalizations are provided. Interestingly, both approaches exploit holomorphicity in the fiber variables, although in quite different ways. Our approach is specific to dimension two, allows for \(L^1\) tensors in the local problem, and applies to the nonlinear rigidity problem as well.

With partial data we obtain semi-global results for both problems, allowing trapping (Theorems~\ref{thm:partial} and~\ref{thm:partialrigidity}). We recover the metric up to isometry, the function, or the tensor up to a potential tensor in the region swept out by observed rays which can be continuously deformed to arbitrarily short chords within the observed family.

The idea of identifying an interior point by the geodesics passing through it appears already in Vargo's proof of lens rigidity \cite[Propositions~2 and~4]{Vargo_09}. Vargo assumes that the metrics are real analytic and uses analyticity to show that the image of a point is independent of the geodesic used to reach it. In their subsequently withdrawn preprint, Alexakis and Lassas \cite[pp.~10--12]{AL-lens} proposed to recover families of focusing geodesics together with their travel times by studying the evolution of circlefronts.

Our proof proceeds in two steps. We first show that the correspondence between geodesics preserves \emph{incidence}, i.e., geodesics passing through a common point for one metric correspond to geodesics passing through a common point for the other. We establish this property on a single geodesic cut using an integral identity involving first integrals of the two geodesic flows, combined with the same angular approximation argument as in the linear problem. Equality of the travel times from the boundary to the corresponding points along each pair of rays then follows from the first variation formula.

\subsection*{AI use statement}
The results and proofs in this paper were developed through an extended interaction between the author and OpenAI's ChatGPT and Codex. The central idea of the proof came from ChatGPT. It consists in introducing a geodesic cut and exploiting the freedom in the choice of first integrals of the geodesic flow to recover information on the cut by an angular approximation argument. This idea underlies both the linear and the nonlinear proofs. The author played a substantial role in developing, simplifying and refining the mathematical arguments, in particular in bringing out their geometric content and the intuition behind them, and the connections between the linear and nonlinear problems. AI was also used extensively in drafting and revising the manuscript. A guiding principle throughout this work was to obtain proofs as simple and transparent as possible.

AI also suggested some far-reaching extensions of the results and proposed proofs of them. The author has not verified those proofs, and they are therefore not included. 

The author has independently verified all proofs presented in this paper and assumes full responsibility for its mathematical content.

\section{Main results} We formulate the main results in this section. 
\subsection{Local results}
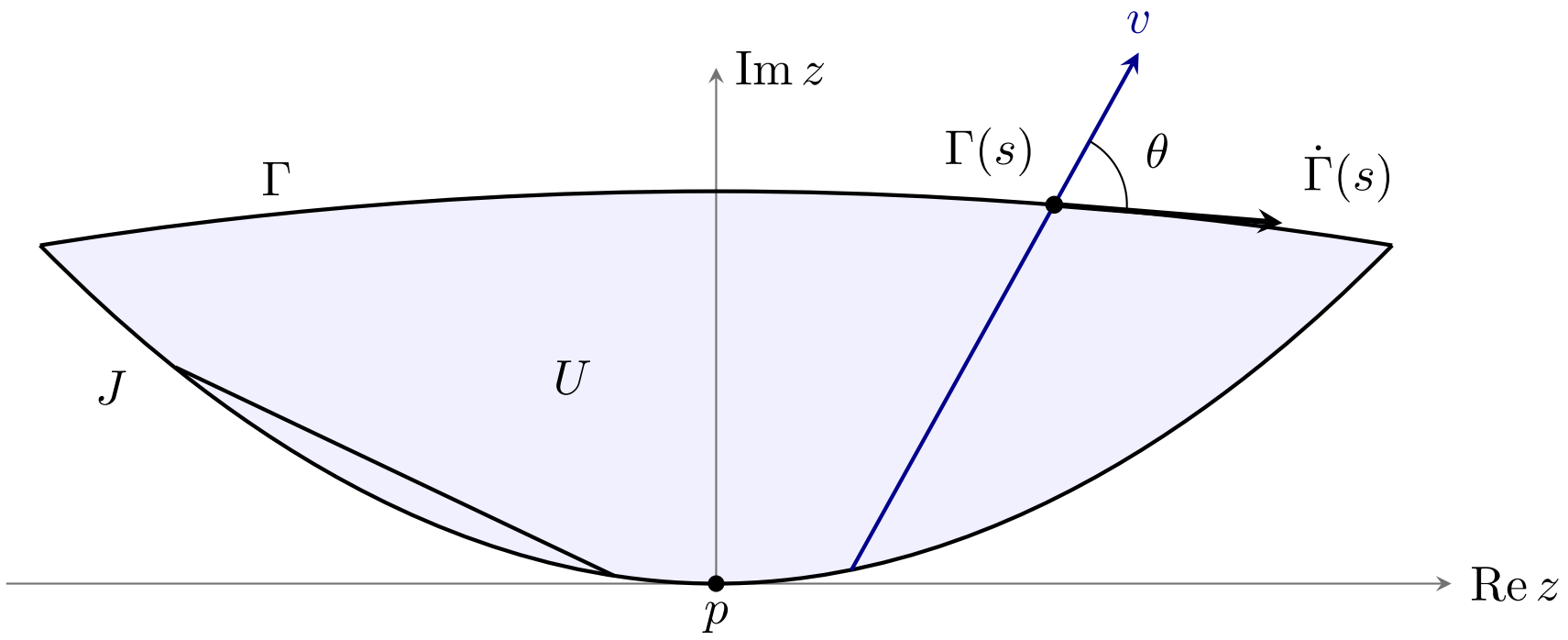
\begin{figure}[!ht]
\centering
\begin{tikzpicture}[scale=1.22,font=\small,>=stealth,
  ray/.style={thick,blue!55!black}]
  \fill[blue!6] (-4,2) parabola bend (0,2.32) (4,2)
    parabola bend (0,0) (-4,2) -- cycle;
  \draw[->,black!55] (-4.2,0) -- (4.35,0) node[right,black] {$\Re z$};
  \draw[->,black!55] (0,0) -- (0,3.05) node[right,black] {$\Im z$};
  \draw[thick] (-4,2) parabola bend (0,0) (4,2);
  \draw[thick] (-4,2) parabola bend (0,2.32) (4,2);
  \node[above] at (-2.6,2.185) {$\Gamma$};
  \node at (-3.58,1.16) {$J$};
  \node at (-.85,1.22) {$U$};
  \fill (0,0) circle (1.4pt) node[below] {$p$};
  \draw[thick] (-3.2,1.28) -- (-.6,.045);
  \coordinate (q) at (2,2.24);
  \draw[ray] (.8,.08) -- (q);
  \draw[ray,->] (q) -- ++(.5,.9) node[above] {$v$};
  \draw[very thick,->] (q) -- ++(1.35,-.108) node[above right] {$\dot\Gamma(s)$};
  \draw (q) ++(-4.57:.43) arc (-4.57:60.95:.43);
  \node at (2.61,2.56) {$\theta$};
  \fill (q) circle (1.5pt) node[above left,yshift=2pt] {$\Gamma(s)$};
\end{tikzpicture}
\caption{The cap $U$ in isothermal coordinates (schematic). Only the integral along the left chord is known. The blue segment has unknown integral $W(s,\theta)$, with $s$ arclength on $\Gamma$ and $\theta$ the angle from $\dot\Gamma(s)$ to $v$.}
\label{fig:cap}
\end{figure}

Let $(M,g)$ be a compact connected smooth Riemannian surface with boundary. Let $p\in \partial M$ be a strictly convex boundary point. Let $J$ be a sufficiently short boundary arc containing $p$ in its interior. We call the short geodesic $\Gamma$ joining its endpoints the \emph{cut} and the open region $U$ bounded by $J$ and $\Gamma$ the \emph{cap}. We are given integrals only over chords with both endpoints on $J$, which we call the observed chords, see Figure~\ref{fig:cap}. We want to reconstruct $f$ in $U$.

We denote the geodesic X-ray transform of functions by $X_g f(\gamma)=\int_\gamma f\dd\ell_g$.

\begin{theorem}[Local injectivity on functions]\label{thm:local}
If $f\in L^1(U)$ and $X_g f(\gamma)=0$ for almost every geodesic chord $\gamma$ of $U$ with both endpoints on $J$, then $f=0$ almost everywhere in $U$.
\end{theorem}

For a symmetric covariant $m$-tensor $f$, $m\ge1$, and a unit-speed geodesic $\gamma$, set
\[
    \widehat f(x,v)=f_x(v,\ldots,v),\qquad
    X_{g,m} f(\gamma)=\int_\gamma \widehat f(\gamma(t),\dot\gamma(t))\dd t.
\]
Denote by $\mathrm{d}^s$ the symmetrized covariant derivative, with symmetrization by averaging.
 Integrating $\mathrm{d}^s k$ along $\gamma$ gives the difference of the endpoint values of $\widehat k$. Thus only the values of $k$ on $J$ affect the data.

\begin{theorem}[Local solenoidal injectivity on tensors]\label{thm:tensors}
For a smooth symmetric $m$-tensor $f$ on $\overline U$, $X_{g,m} f=0$ on all observed chords if and only if
\begin{equation}\label{eq:gauge}
    f=\mathrm{d}^s k\quad\text{in }U,\qquad k|_J=0
\end{equation}
for a smooth symmetric $(m-1)$-tensor $k$ on $\overline U$. For $f\in L^1(U;S^mT^*M)$, vanishing of $X_{g,m}f$ on almost every observed chord is equivalent to the existence of a tensor $k\in L^1(U;S^{m-1}T^*M)$ satisfying \eqref{eq:weakgauge} of Section~\ref{sec:tensors}.
\end{theorem}

The corresponding nonlinear problem is to determine the metric up to a change of coordinates fixing the observed arc. By a common boundary or boundary arc of two surfaces, we mean that a diffeomorphism identifying the respective boundaries or arcs is given.

The scattering relation $\mathcal S_g$ maps a strictly incoming unit vector whose geodesic returns transversely to the outgoing unit vector at its first return, including the base point. The lens data consist of the scattering relation and the corresponding travel times. When the induced boundary metrics agree, we identify incoming and outgoing unit vectors of the two metrics by their tangential components at corresponding boundary points.

\begin{theorem}[Local boundary rigidity]\label{thm:rigidity}
Let $(M_j,g_j)$, $j=1,2$, be smooth Riemannian surfaces with a common boundary arc $J$, and let $p$ be an interior point of $J$. Suppose that the boundary is strictly convex at $p$ with respect to both metrics. If the Riemannian distances $d_1,d_2$ agree on $J\times J$ near $(p,p)$, there is a diffeomorphism $F$ between neighborhoods of $p$ fixing the boundary near $p$ and satisfying $F^*g_2=g_1$. 

The same conclusion holds if the induced boundary metrics agree near \(p\) and the local lens data agree near tangency.  
\end{theorem}


\subsection{Global results}
A \textit{ray} is an oriented, maximal unit-speed geodesic segment of finite length with both endpoints on \(\partial M\).  By strict convexity, both intersections with the boundary are transverse. We label each ray by its incoming unit vector $z=(x,v)$. We call $M$ nontrapping if every unit-speed geodesic reaches the boundary in finite time in both directions.

\begin{theorem}[Global injectivity]\label{thm:continuation}
Let $(M,g)$ be a smooth compact connected nontrapping Riemannian surface with nonempty strictly convex boundary.
\begin{enumerate}
\item If $f\in L^1(M)$ has zero integral on almost every ray, then $f=0$ a.e.\ in $M$.
\item If a smooth symmetric $m$-tensor $f$, $m\ge1$, satisfies $X_{g,m} f=0$, then $f=\mathrm{d}^s k$ for a smooth symmetric $(m-1)$-tensor $k$ vanishing on $\partial M$.
\end{enumerate}
\end{theorem}

\begin{theorem}[Global scattering and lens rigidity]\label{thm:globalrigidity}
Let $(M,g)$ and $(\widetilde M,\widetilde g)$ be smooth compact connected Riemannian surfaces with the same nonempty strictly convex boundary and the same induced boundary metric. Assume that $(M,g)$ is nontrapping. If both scattering relations are defined and agree for every strictly incoming unit vector, there is a boundary-fixing isometry $F: (M,g) \to(\widetilde M, \widetilde g)$.
\end{theorem}

Both global theorems allow conjugate points. Under the assumptions of Theorem~\ref{thm:globalrigidity}, $(\widetilde M,\widetilde g)$ is automatically nontrapping by the argument in \S\ref{subsec:nontrapping}. We show below that the travel times also agree.

\begin{remark}
When $(M,g)$ is simple, Wen \cite{Wen_2015} proved scattering rigidity without assuming strict convexity of $\partial\widetilde M$. See also Croke and Wen \cite{CrokeWen} on the relation between scattering and lens data. We expect that strict convexity of $\partial\widetilde M$ can also be dropped in Theorem~\ref{thm:globalrigidity}. The behavior of the scattering relation near tangency suggests that either the two boundary geodesic curvatures agree or $\partial\widetilde M$ is totally geodesic. With full data, a winding number argument appears to exclude the latter possibility even in the presence of conjugate points. We leave this question for a subsequent version.
\end{remark}

Boundary distances alone record only minimizing rays. On a simple surface they give the full lens data by differentiation, as first observed by Michel \cite{Michel}. For a range characterization and Fredholm-type inversion formulas for the ray transform of functions and one-forms on simple surfaces, see \cite{PestovU04}.

\subsection{Partial data}\label{subsec:observations}
Let $(M,g)$ be a smooth compact connected Riemannian surface with strictly convex boundary. The surface may have trapped geodesics. Let $A\subset\partial M$ be relatively open and let $\mathcal G$ be an open family of observed rays with both endpoints in $A$. By reversibility, we may assume that $\mathcal G$ contains both orientations of each ray. Assume that $\mathcal G$ contains all sufficiently short chords near each point of $A$. Assume also that each ray in $\mathcal G$ can be continuously deformed within $\mathcal G$ to a short chord which then shrinks to a point of $A$ through chords in $\mathcal G$. Let $O$ be the union of the open segments of the rays in $\mathcal G$ and set $M_0=O\cup A$.

\begin{theorem}[Semi-global injectivity from partial data]\label{thm:partial}
If $f\in L^1(M)$ and $X_g f=0$ on almost every ray in $\mathcal G$, then $f=0$ a.e.\ in $O$. If $f$ is a smooth symmetric $m$-tensor on $M$, $m\ge1$, and $X_{g,m}f=0$ on $\mathcal G$, then $f=\mathrm{d}^s k$ on $M_0$ for a single smooth symmetric $(m-1)$-tensor $k$ vanishing on $A$.
\end{theorem}

\begin{theorem}[Semi-global scattering rigidity from partial data]\label{thm:partialrigidity}
Let $(\widetilde M,\widetilde g)$ be a smooth compact connected Riemannian surface with the same boundary portion $A$ and the same induced metric on $A$. Assume that $\partial\widetilde M$ is strictly convex along $A$ and that the scattering relations agree on $\mathcal G$. More precisely, for each ray in $\mathcal G$ the $\widetilde g$-geodesic with the corresponding incoming unit vector returns transversely to $\partial\widetilde M$. At its first return it has the same exit point in $A$ and the same tangential component of the exit velocity. Let $\widetilde M_0$ be the union of $A$ and the open segments of these paired rays. Then there is an isometry $F:(M_0,g)\to(\widetilde M_0,\widetilde g)$ fixing $A$.
\end{theorem}

\begin{remark}
For partial data, it appears that the strict convexity assumption on $\partial\widetilde M$ cannot be omitted. As Wen \cite{Wen_2015} observed, the invisible Eaton lens has totally geodesic boundary and the same scattering relation near tangency as the Euclidean unit disc. We expect that smoothing out the singularity at the center preserves the scattering relation for rays sufficiently close to tangency and that their travel times exceed those in the Euclidean disc by $2\pi$, corresponding to one extra turn.
\end{remark}

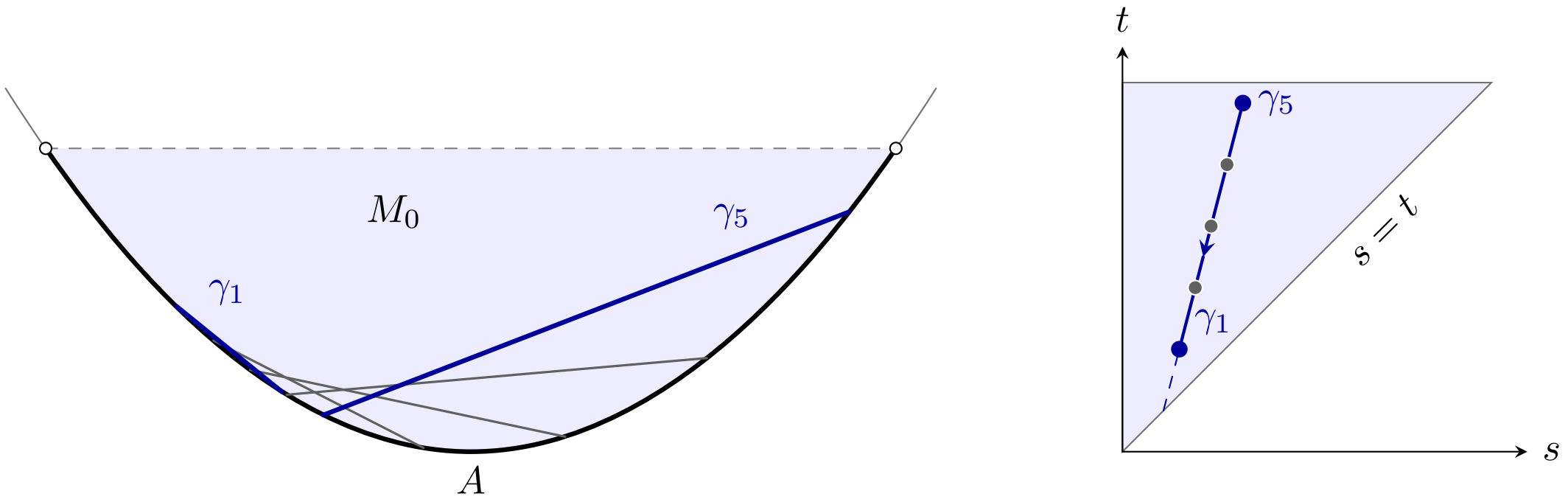
\begin{figure}[!ht]
\centering
\begin{tikzpicture}[font=\small,>=stealth,line cap=round]
  \begin{scope}[x=1.06cm,y=1.26cm]
    \fill[blue!7] (-3.6,2.16) parabola bend (0,0) (3.6,2.16) -- cycle;
    \draw[black!50,dashed] (-3.6,2.16)--(3.6,2.16);
    \draw[black!55] (-3.94,2.5873) parabola bend (0,0) (3.94,2.5873);
    \draw[very thick] (-3.6,2.16) parabola bend (0,0) (3.6,2.16);
    \foreach \t in {.2,.4,.6,.8,1}{
      \pgfmathsetmacro{\leftx}{-2.8+1.55*\t}
      \pgfmathsetmacro{\rightx}{-2.8+6*\t}
      \draw[black!62,semithick] (\leftx,{\leftx*\leftx/6})--(\rightx,{\rightx*\rightx/6});
    }
    \draw[blue!60!black,very thick] (-2.49,1.03335)--(-1.6,.42667);
    \draw[blue!60!black,very thick] (-1.25,.26042)--(3.2,1.70667);
    \node at (-.65,1.71) {$M_0$};
    \node[below] at (0,0) {$A$};
    \node[blue!60!black,above right] at (-2.35,.94) {$\gamma_1$};
    \node[blue!60!black,above left] at (2.5,1.48) {$\gamma_5$};
    \foreach \x in {-3.6,3.6}
      \filldraw[fill=white] (\x,2.16) circle (1.5pt);
  \end{scope}
  \begin{scope}[shift={(5.85,0)},scale=.46]
    \fill[blue!7] (0,0)--(0,7.2)--(7.2,7.2)--cycle;
    \draw[black!55] (0,0)--(0,7.2)--(7.2,7.2)--cycle;
    \draw[->] (0,0)--(7.9,0) node[right] {$s$};
    \draw[->] (0,0)--(0,7.9) node[above] {$t$};
    \node[rotate=45,below] at (4.7,4.7) {$s=t$};
    \draw[blue!60!black,dashed] (.8,.8)--(1.11,2);
    \draw[blue!60!black,thick,->] (2.35,6.8)--(1.575,3.8);
    \draw[blue!60!black,thick] (1.575,3.8)--(1.11,2);
    \foreach \j in {1,...,5}
      \filldraw[fill=black!62,draw=white] ({.8+.31*\j},{.8+1.2*\j}) circle (4pt);
    \fill[blue!60!black] (1.11,2) circle (4.6pt) node[above right=0pt] {$\gamma_1$};
    \fill[blue!60!black] (2.35,6.8) circle (4.6pt) node[right] {$\gamma_5$};
  \end{scope}
\end{tikzpicture}
\caption{Deforming an observed ray to a short chord in Theorems~\ref{thm:partial} and~\ref{thm:partialrigidity}. On the left, the bold arc $A$ and the shaded cap form $M_0$. On the right, each chord is represented by its ordered endpoints $s<t$ on $A$. The five marked points give the five chords on the left. As the path approaches the diagonal, the chords shrink. They may cross during the deformation.}
\label{fig:deform}
\end{figure}

For example, on a simple surface, let $A$ be a connected open arc and assume the data are given for all chords with both endpoints in $A$. Moving one endpoint along $A$ towards the other shrinks each chord to a point, even for a long arc. Figure~\ref{fig:deform} illustrates a deformation in which both endpoints move. For related support theorems on analytic simple manifolds see \cite{Venky09,SV}.

\subsection{Main ideas of the proofs}
In dimensions $n\ge3$, Uhlmann and Vasy \cite{UV:local} average the geodesic X-ray data over directions through each point with a cutoff which narrows as the point approaches an artificial boundary. After conjugation by an exponential weight they obtain an elliptic operator in the scattering calculus. In dimension two a covector determines a unique normal line, and the geodesic in this direction may be missing from the data.

We use a family of test functions constant along the geodesic flow, called \emph{first integrals}. Suppose the known integrals of a function $f$ vanish. Denote by $W(s,\theta)$ the integral of $f$ along the geodesic segment from $J$ to $\Gamma(s)$ shown in blue in Figure~\ref{fig:cap}. Here $s$ is arclength along the cut and $\theta$ is the angle measured counterclockwise from $\dot\Gamma(s)$ to the exit velocity $v$.

Let $h$ be an even first integral with zero mean on each unit circle. We integrate $fh$ over the unit tangent bundle of the cap $U$. Integrating first over directions gives zero. Integrating instead along geodesics by Santal\'o's formula leaves only the partial integrals $W(s,\theta)$, each counted twice since $h$ is even. Thus
\begin{equation}\label{eq:introflux}
  \int_\Gamma\int_0^\pi W(s,\theta)h(s,\theta)\sin\theta
             \dd\theta\dd s=0.
\end{equation}
Here $h(s,\theta)$ is the value at the cut and $\sin\theta$ is the normal component of the velocity. How much freedom do we have in choosing these values?

The key is that first integrals with strictly positive angular Fourier modes have zero mean and retain this property under multiplication. In Sections~\ref{sec:mean}--\ref{sec:approx} we construct two even first integrals $A,B$ with nonnegative modes, with the modes of $B$ starting at $2$. The products $BP(A,B)$, with $P$ polynomial, are therefore admissible tests in \eqref{eq:introflux}. We show that their traces approximate
\[
       \phi(s)e^{2\i k\theta},\qquad k=1,2,\ldots,
\]
for arbitrary continuous $\phi$, in $L^1$ for the measure $|W|\sin\theta\dd s\dd\theta$. Taking $f$ real gives the negative frequencies as well. Hence $W(s,\theta)\sin\theta=c(s)$.

There are two ways to finish. On a single cut, we can take $W\sin\theta=c(s)$ outside the inner integral in \eqref{eq:introflux}, leaving only the angular mean of $h$. We can now use the general flux identity \eqref{eq:flux} for arbitrary even first integrals. By Lemma~\ref{lem:means} we can prescribe their angular means arbitrarily in $C_0^\infty(U)$, so the means vanish on the cut and we obtain $f=0$. Alternatively, vary the cut as in Section~\ref{sec:fan}. The partial integral $W$ is now defined in the interior and is integrable in direction at almost every point. This rules out a nonzero multiple of $1/\sin\theta$. Differentiating $W=0$ along the flow gives $f=0$. For an $m$-tensor the surviving modes instead give a homogeneous polynomial of degree $m-1$ in the velocity, precisely the potential in Theorem~\ref{thm:tensors}.

For two metrics we pair rays by their entrance points and angles. Do the partners of rays through one point still pass through a common point? In Section~\ref{sec:rigidity} we multiply a first integral for one metric by a first integral for the other at the entrance. The resulting orthogonality relation and the Fourier lemma show that the point where the partner ray meets the second cut depends only on the point of intersection with the first cut. This proves the required incidence property. First variation then gives equality of the travel times to the paired points. Varying the cut in the same fan as in the linear problem, we can now differentiate along the paired rays to recover the metric.

Finally, a long ray may meet the unknown region several times. In Section~\ref{sec:continuation} we isolate a single short segment by comparing the values of $W$ at its two ends. For the metric we compare the points reached at equal travel times. This is what allows us to continue the local results even in the presence of conjugate points.

\section{The cap and the flux identity}\label{sec:cap}

We begin the proof of Theorem~\ref{thm:local}. We may take $f$ real. We work in a sufficiently small geodesically convex neighborhood of \(p\) in an extension of the surface across the boundary. By strict geodesic convexity, the  sufficiently short chord $\Gamma$ lies on the interior side of $J$ except at its endpoints. No other geodesic in this neighborhood can meet $\Gamma$ twice, by uniqueness of the geodesic joining two points. Thus the only chords of $U$ for which the integral of $f$ is unknown join $J$ to $\Gamma$.

In isothermal coordinates $w$ centered at $p$ with inward normal up, $g=e^{2\sigma_0(w)}|dw|^2$. Set $\eps=2\int_J|dw|$ and introduce the rescaled variable $z$ by $w=\eps z$. Then
\[
    g=(\eps e^{\sigma_0(0)})^2 e^{2\sigma_\eps(z)}|dz|^2,\qquad
    \sigma_\eps(z)=\sigma_0(\eps z)-\sigma_0(0).
\]
We drop the constant factor, which preserves the unparametrized geodesics and divides the arclength integrals of scalar functions by $\eps e^{\sigma_0(0)}$. We continue to denote the rescaled metric $e^{2\sigma}|dz|^2$ by $g$, where $\sigma=\sigma_\eps$. As $\eps\to0$, $\sigma\to0$ in $C^\infty$ on every fixed closed disc.

In the $z$-coordinates, which we identify with a complex variable, $J$ has Euclidean length $1/2$ and lies in $|z|\le1/2$. Its slope is $O(\eps)$ since the tangent at $p$ is horizontal. Thus its endpoints have horizontal separation $1/2+O(\eps^2)$ and vertical one $O(\eps)$. By smooth dependence on the metric and the endpoints, $\Gamma$ also has slope $O(\eps)$ and $\overline U$ lies in the unit disc for $0<\eps\ll1$. Parametrize $\Gamma$ from left to right by $g$-arclength $s$ on a closed interval $I$, taking $s=0$ where it crosses the imaginary axis. We regard $\Gamma(s)$ as a complex-valued function of arclength. Since $\Gamma(0)=O(\eps)$, $\dot\Gamma(0)=1+O(\eps)$, and the Christoffel symbols are $O(\eps)$ in $C^\infty$, the geodesic equation gives
\[
    \Gamma(s)=s+O(\eps)\quad\text{in }C^\infty(I).
\]

At $\Gamma(s)$ let $v$ be an outward unit vector making the $g$-angle $\theta\in(0,\pi)$ with $\dot\Gamma(s)$, measured counterclockwise. For almost every $(s,\theta)$ let $W(s,\theta)$ be the integral of $f$ from $J$ to $\Gamma(s)$ along the geodesic exiting with velocity $v$, see Figure~\ref{fig:cap}. For functions of the cut variables $(s,\theta)$ we use the bilinear form
\begin{equation}\label{eq:L}
    L_\Gamma(W,b):=\int_I\int_0^\pi W(s,\theta)b(s,\theta)\sin\theta
                     \dd\theta\dd s.
\end{equation}
Here we take $W\sin\theta\in L^1(I\times(0,\pi))$ and $b$ bounded and measurable.

Write $SU$ for the unit tangent bundle over $U$. A continuous function $h$ on $S\overline U$ is a \emph{first integral} if $h(\gamma(\tau),\dot\gamma(\tau))$ is constant along each unit-speed geodesic in $\overline U$. A first integral is also called an \emph{invariant function}. We call $h$ even if $h(x,-v)=h(x,v)$ and denote its angular mean by
\[
  \langle h\rangle(x):=\frac{1}{2\pi}\int_{S_xM}h(x,v)\dd S_x(v),
\]
where $\dd S_x$ is the arclength measure induced by $g_x$ on the unit circle $S_xM$. In $L_\Gamma(W,h)$ we use the trace $h(s,\theta)=h(\Gamma(s),v)$ on the cut.

\begin{lemma}[Flux identity]\label{lem:flux}
Let $f$ satisfy the hypotheses of Theorem~\ref{thm:local}. For every continuous even first integral $h$,
\begin{equation}\label{eq:flux}
    \pi\int_U f(x)\langle h\rangle(x)\dd V_g(x)=L_\Gamma(W,h).
\end{equation}
\end{lemma}

\begin{proof}
Integrating first over the unit circles with respect to the Liouville measure $\dd\Sigma(x,v)=\dd V_g(x)\dd S_x(v)$ gives
\[
  \int_{SU} f(x)h(x,v)\dd\Sigma(x,v)
      =2\pi\int_U f(x)\langle h\rangle(x)\dd V_g(x).
\]
We now evaluate the same integral along geodesics by Santal\'o's formula, see, e.g., \cite[Proposition~3.6.6]{Gabriel_G_M_book}. 
The rays have bounded length in $U$ since $|z|^2$ has uniformly positive second derivative along unit-speed geodesics in the rescaled chart. Tangent rays and rays through the corners form a set of measure zero. On the remaining rays the same change of variables to the incoming unit vector and travel time applies to any integrable function on $SU$.

Since $h$ is constant along each oriented chord, it factors out of the integral along the chord. Chords with both endpoints on $J$ contribute zero by hypothesis. Each remaining chord occurs twice, once in each orientation, with equal contributions since $h$ is even. Choose the orientation exiting through $\Gamma$. The outward normal component of $v$ is $\sin\theta$, so the exit measure there is $\sin\theta\dd\theta\dd s$. The integral over $SU$ is therefore $2L_\Gamma(W,h)$.

The same argument with $|f|$ and $h=1$, retaining only chords meeting $\Gamma$, gives
\begin{equation}\label{eq:weighted}
  \int_I\int_0^\pi |W(s,\theta)|\sin\theta\dd\theta\dd s
       \le \pi\|f\|_{L^1(U)}.
\end{equation}
Thus $L_\Gamma(W,b)$ is well defined for every bounded measurable $b$, and we may pass to uniformly bounded almost everywhere limits in $b$.
\end{proof}

\section{Prescribing the angular mean}\label{sec:mean}

In the rescaled coordinates of Section~\ref{sec:cap}, write $D_j=\{|z|<j\}$, so that $\overline U\subset D_1$. We prove the following lemma in Appendix~\ref{app:means}.

\begin{lemma}[Prescribing the angular mean]\label{lem:means}
For sufficiently small $\eps$ and every $\psi\in H^7(D_2)$ there is an even first integral $H$ of the geodesic flow of $g$ on $SD_1$ such that
\[
    \langle H\rangle=\psi\quad\text{on }D_1,\qquad
    \|H\|_{C^4(SD_1)}\le C\|\psi\|_{H^7(D_2)},
\]
where $C$ is independent of $\eps$.
\end{lemma}

We use the lemma twice. In \S\ref{subsec:modes} we make small $C^4$ corrections to two first integrals so that their angular means are exactly $z$ and $0$. In \S\ref{subsec:functions}, once we know that $W(s,\theta)\sin\theta=c(s)$, the integral $L_\Gamma(W,H)$ depends only on the angular mean of $H$ on $\Gamma$. Prescribing this mean throughout $D_1$ to be an arbitrary $\psi\in C_0^\infty(U)$ extended by zero, we obtain $\int_U f\psi\dd V_g=0$ from \eqref{eq:flux}, since $\psi$ vanishes on $\Gamma$.

\section{First integrals on the cut}\label{sec:cut}

\subsection{Overview}
To complete the argument of Section~\ref{sec:mean}, it remains to show that $W(s,\theta)\sin\theta$ is independent of $\theta$ for almost every $s$. We first eliminate the unknown $f$ from the flux identity \eqref{eq:flux} by choosing even first integrals $h$ with zero angular mean throughout $U$. Since $f$ is independent of direction, $\langle fh\rangle=f\langle h\rangle=0$ almost everywhere in $U$. Thus $L_\Gamma(W,h)=0$ for every such $h$.

The angular mean of $h$ is its zeroth Fourier coefficient. We must therefore avoid the zero mode in our tests throughout $U$ while keeping their traces on $\Gamma$ rich enough to test each nonzero mode separately and to localize along the cut. This leaves only the zero mode $c(s)$ of $W\sin\theta$, which, as we saw in Section~\ref{sec:mean}, we need not determine.

Set $u=e^{2\i\theta}$. As $\theta$ runs from $0$ to $\pi$, $u$ runs once around the circle. Thus the powers $u^k$ give the angular Fourier modes of an even function of the direction.

\begin{lemma}[Angular moments on the cut]\label{lem:moments}
Under the hypotheses of Theorem~\ref{thm:local}, for sufficiently small $\eps$ we have
\begin{equation}\label{eq:goal}
    L_\Gamma\big(W,\phi(s)u^k\big)=0,\qquad \phi\in C(I),\quad k\in\mathbb Z\setminus\{0\}.
\end{equation}
\end{lemma}

The factor $\phi(s)$ in \eqref{eq:goal} lets us restrict the test to an arbitrarily short subarc of $\Gamma$. The test $\phi(s)u^k$ has zero angular mean on the cut. The difficulty is to approximate it by traces of even first integrals with zero angular mean throughout $U$. By \eqref{eq:L}, approximation in $L^1(|W|\sin\theta\dd\theta\dd s)$ suffices. Since $W$ is real, it is enough to consider $k\ge1$.

We can generate many even first integrals from a few by taking products. Even if each factor has zero angular mean, however, two opposite modes can produce the zero mode in the product.

We therefore seek two even first integrals $A,B$ with only nonnegative angular Fourier modes in $A$ and strictly positive modes in $B$. Since Fourier indices add under multiplication, $P(A,B)$ has only nonnegative modes for every polynomial $P$. The extra factor $B$ in $BP(A,B)$ makes all the modes strictly positive.

In the isothermal chart we measure the direction angle $\varphi$ from the positive real axis. On the cut we measure $\theta$ from $\dot\Gamma(s)$, so $\varphi=\theta+\arg\dot\Gamma(s)$ modulo $2\pi$. The restriction on the modes also allows us to extend $A,B$ holomorphically to the unit disc $\D$ in the variable $\nu=e^{2\i\varphi}$. For fiberwise holomorphic functions and their products, see \cite[\S 6.1, in particular Definition~6.1.14 and Lemma~6.1.18]{Gabriel_G_M_book}.

We first construct $A,B$ in the flat model and then for the rescaled metric. The flat model shows how to recover the cut variables $s,u$ from $A,B$ and why tangency causes a difficulty. We resolve it in \S\S\ref{subsec:tangency}--\ref{subsec:quotient} and complete the proof of Lemma~\ref{lem:moments} by polynomial approximation in \S\S\ref{subsec:polynomials}--\ref{subsec:functions}.

\subsection{The flat model}\label{subsec:flat}
Write $v=e^{-\sigma(z)}e^{\i\varphi}$. In the Euclidean case an oriented line $\ell$ through $z$ is determined by its direction $e^{\i\varphi}$ and signed distance
\[
    d=\Im(ze^{-\i\varphi})
      =\frac{ze^{-\i\varphi}-\bar z e^{\i\varphi}}{2\i}.
\]
Both quantities are constant along $\ell$ and change sign under reversal. Multiplication by $e^{\i\varphi}$ shifts the modes $-1,1$ of $d$ to $0,2$. Normalizing the product to have mean $z$ and squaring the direction, we obtain the even first integrals
\[
    A_0:=2\i e^{\i\varphi}d=z-e^{2\i\varphi}\bar z,\qquad
    B_0:=e^{2\i\varphi}.
\]
Geometrically, $A_0$ is the reflection of the origin across $\ell$, while $B_0$ determines the unoriented direction of $\ell$. To find where $\ell$ meets the cut, consider the reflection
\[
    R_\ell(\zeta)=z+\nu\overline{(\zeta-z)}=A_0+B_0\bar\zeta.
\]
In the flat model the cut lies on the real axis. Its intersection $s$ with $\ell$ is fixed by the reflection, so $s=A_0+B_0s$. Also $\varphi=\theta$ for the orientation exiting through the cut. Thus we recover both variables in \eqref{eq:goal} from
\[
    s=\frac{A_0}{1-B_0},\qquad u=B_0.
\]
The denominator vanishes precisely at tangency. In that case $\ell$ contains the cut and there is no distinguished intersection point.

\subsection{Construction of the first integrals}\label{subsec:modes}

Recall that the zero mode of our test $h$ must vanish for \eqref{eq:flux} to give $L_\Gamma(W,h)=0$ independently of $f$. We now construct the two first integrals from which we will form the tests $h=BP(A,B)$.

\begin{lemma}\label{lem:AB}
For sufficiently small $\eps$ there are even first integrals $A,B$ of the geodesic flow of $g$ on $SD_1$ with $\langle A\rangle=z$ and $\langle B\rangle=0$. Both have only nonnegative angular Fourier modes. Their holomorphic extensions in $\nu=e^{2\i\varphi}$ satisfy
\[
   (A,B)\longrightarrow (A_0,B_0)
   \quad\text{in } C^2(\overline D_1\times\overline{\D})
   \quad\text{as }\eps\to0.
\]
\end{lemma}

\begin{proof}
Perturbing $A_0,B_0$ to first integrals for $g$ may change their means and introduce negative modes. We first restore the means and then remove the negative modes.

For each geodesic through $D_2$, evaluate $A_0,B_0$ at the point and direction where the geodesic comes closest to the origin in the $z$-plane. This gives even first integrals $\widetilde A,\widetilde B$ on $SD_2$. Indeed, with Euclidean arclength $l$ measured from any point of $D_2$, the geodesic $\gamma(l)$ converges in $C^\infty([-4,4])$ to the straight line with the same initial data as $\eps\to0$, uniformly in the initial point and direction. Thus $(|\gamma|^2)''>1$ and the minimum is attained in the interior. By the implicit function theorem, the minimizing point and the direction there depend smoothly on the initial data and on $\eps$ down to $\eps=0$.

We identify the unit circles for the different metrics by the angle $\varphi$, writing $v=e^{-\sigma_\eps(z)}e^{\i\varphi}$. Since $A_0,B_0$ are constant along straight lines, we obtain
\[
    (\widetilde A,\widetilde B)\longrightarrow(A_0,B_0)
    \quad\text{in }C^\infty(\overline D_2\times S^1)
    \quad\text{as }\eps\to0.
\]

Apply Lemma~\ref{lem:means} with $\psi=z-\langle\widetilde A\rangle$ and $\psi=-\langle\widetilde B\rangle$. Both tend to zero in $H^7(D_2)$. Adding the respective corrections to $\widetilde A,\widetilde B$ gives even first integrals $A',B'$ on $SD_1$ with
\[
 \langle A'\rangle=\langle A_0\rangle=z,\qquad
 \langle B'\rangle=\langle B_0\rangle=0,\qquad
 (A',B')\longrightarrow(A_0,B_0)\quad\text{in }C^4.
\]

The unit-speed geodesic vector field is
\[
 G_g=e^{-\sigma}\big(e^{\i\varphi}\partial_z+e^{-\i\varphi}\partial_{\bar z}
       +(\sigma_y\cos\varphi-\sigma_x\sin\varphi)\partial_\varphi\big).
\]
Let $\Pi$ retain the nonnegative modes in $\varphi$. For any $C^4$ even first integral $H$,
\begin{equation}\label{eq:projection}
 G_g\Pi H=-G_g(1-\Pi)H=e^{-\sigma-\i\varphi}\partial_{\bar z}\langle H\rangle .
\end{equation}
This is the even first integral case of the Pestov--Uhlmann commutator formula \cite[Theorem~1.5]{PestovU}, written in terms of the Fourier projection. See also \cite[Proposition~2.2]{PaternainSU_13}. Indeed, $G_g$ shifts modes by $\pm1$, so the first two expressions have only mode $-1$ in common. In $G_g\Pi H$, it comes from the mean alone.

Since the means of $A',B'$ are holomorphic in $z$, \eqref{eq:projection} implies that $A:=\Pi A'$ and $B:=\Pi B'$ are first integrals. It is essential that $\Pi$ retain the zero mode of $A'$, since $G_g(A-z)=-e^{-\sigma+\i\varphi}\ne0$. The mean of $B'$ already vanishes, so $B$ has only strictly positive modes.

The Fourier series of $A,B$ are power series in $\nu$. After $j\le2$ base derivatives, integration by parts bounds the coefficients of $\nu^k$, $k\ge1$, by $Ck^{j-4}$ uniformly in $\eps$. Thus the series still converge uniformly on the closed disc after $2-j$ further derivatives in $\nu$. The $C^4$ convergence of $A',B'$ to $A_0,B_0$ therefore gives the asserted $C^2$ convergence.
\end{proof}

Since Fourier indices add, the factor $B$ ensures that $BP(A,B)$ has zero angular mean throughout $U$. Lemma~\ref{lem:flux} now gives
\begin{equation}\label{eq:tests}
    L_\Gamma\big(W,B P(A,B)\big)=0 \qquad\text{for every polynomial }P.
\end{equation}
To pass from \eqref{eq:tests} to \eqref{eq:goal} for $k\ge1$, it remains to approximate $\phi(s)u^k$ by traces of $BP(A,B)$ in $L^1(|W|\sin\theta\dd\theta\dd s)$.

\subsection{Division at tangency}\label{subsec:tangency}
In the flat model we recovered the position along the cut from $s=A_0/(1-B_0)$. We now seek an analogous quotient close to $s$ in $C^1$. Since division at tangency costs one derivative, this is where we use the $C^2$ convergence in Lemma~\ref{lem:AB}.

We denote the restrictions of $A,B$ to the cut by the same letters, writing, with some abuse of notation, 
\[
    A(s,u)=A\big(\Gamma(s),e^{2\i\arg\dot\Gamma(s)}u\big),
    \qquad (s,u)\in K:=I\times\overline{\D},
\]
and similarly for $B$. Since $\Gamma(s)=s+O(\eps)$ in $C^\infty(I)$, the restricted pair is $C^2$-close on $K$ to $(s(1-u),u)$. At $u=1$ the direction is tangent to $\Gamma$. Thus the values
\[
    A_*:=A(s,1),\qquad B_*:=B(s,1)
\]
are independent of $s$ since $A,B$ are first integrals of the geodesic flow and $\Gamma$ itself is a geodesic. For $u\ne1$ set
\begin{equation}\label{eq:coords}
    w(s,u)=\frac{A(s,u)-A_*}{B_*-B(s,u)},\qquad
    \Phi(s,u)=(w(s,u),B(s,u)).
\end{equation}
In the flat model $A_*=0$, $B_*=1$ and $w(s,u)=s$. In general, both numerator and denominator vanish at $u=1$. Dividing each by $1-u$ costs one derivative, since 
\[
    \frac{H(s,1)-H(s,u)}{1-u}
       =\int_0^1 \partial_u H(s,u+\tau(1-u))\dd\tau .
\]
After division, the numerator and denominator are close to $s$ and $1$, respectively, in $C^1(K)$. Thus $w$ extends across $u=1$ and $\Phi$ is arbitrarily close to $(s,u)$ in $C^1(K)$ for small $\eps$.

The quotient $(A-A_*)/(B_*-B)$ is a first integral on the part of $SD_1$ where $B\ne B_*$. The singularity is removable \emph{on the cut}, but the extension cannot be the trace of a continuous first integral on $SD_1$. Indeed, $w(s,1)$ varies with $s$ since $\partial_s w(s,1)$ is close to $1$, whereas every first integral is constant along the lift $(\Gamma(s),\dot\Gamma(s))$ of $\Gamma$. For the same reason, no sequence of polynomials in $A,B$ can converge uniformly to $w$ on $K$.

\subsection{Regularization of the quotient}\label{subsec:quotient}
We would like to replace $A$ by $w$ in \eqref{eq:tests}. On the cut, $w$ is holomorphic in $u$ for $|u|<1$, so $BP(w,B)$ has zero angular mean there. The flux identity \eqref{eq:flux}, however, requires a test with zero angular mean throughout $U$ to eliminate $f$. Even in the flat model, for $z=x+\i y$ we have
\[
    w=\frac{z-\nu\bar z}{1-\nu}=x-y\cot\varphi.
\]
This is the abscissa of the intersection of the line through $z$ in direction $e^{\i\varphi}$ with the real axis. On the cut $w=x$, but for $y\ne0$ the intersection escapes to infinity as $\varphi\to0$. Thus even $Bw$ need not be integrable in the angle.

We therefore approximate $P(w,B)$ on the cut by polynomials $P_j(A,B)$. Each $BP_j(A,B)$ is an even first integral with zero angular mean throughout $U$, so we can apply \eqref{eq:tests} and pass to the limit in the boundary integral alone.

In the flat model we move the pole of $(1-u)^{-1}$ from $1$ to $1+\eta$, outside the closed unit disc. For each $\eta>0$,
\[
    \frac{A_0}{1+\eta-B_0}
    =\sum_{j=0}^\infty\frac{A_0 B_0^j}{(1+\eta)^{j+1}}
    =s\,\frac{1-u}{1+\eta-u}.
\]
The series converges uniformly on $K$ since $B_0=u$. The last expression is bounded in modulus by $|s|$ and tends to $s$ as $\eta\downarrow0$ for $u\ne1$.

For the perturbed metric, $|B/(\eta+B_*)|$ need not be less than $1$ on $K$ for small $\eta$. However, since $(B_*-B)/(1-u)$ is close to $1$ and $\Re(1-u)\ge0$, we have
\[
    |\eta+B_*-B|\ge \tfrac12(\eta+|1-u|),\qquad
    |A-A_*|\le C_0|1-u|,\qquad \eta>0.
\]
Thus the ray $B_*+(0,\infty)$ misses $B(K)$, so the pole $B_*+\eta$ lies in the unbounded component of $\mathbb C\setminus B(K)$. By Runge's theorem \cite[Theorem~13.7]{Rudin}, applied after filling in the bounded complementary components of $B(K)$, the function $\zeta\mapsto(\eta+B_*-\zeta)^{-1}$ is a uniform limit of polynomials on $B(K)$. Hence for every $\eta>0$,
\[
    w_\eta=\frac{A-A_*}{\eta+B_*-B}
\]
is a uniform limit on $K$ of polynomials in $A,B$. The estimates above give $|w_\eta|\le 2C_0$, and $w_\eta\to w$ as $\eta\downarrow0$ for $u\ne1$.

Let $\mu$ be any finite positive measure on $I\times(0,\pi)$ and $1\le p<\infty$. By dominated convergence, for every polynomial $P$,
\begin{equation}\label{eq:divided}
    P(w,B)=\lim_{\eta\downarrow0}P(w_\eta,B)\quad\text{in }L^p(\mu).
\end{equation}
Thus $P(w,B)$ belongs to the $L^p(\mu)$ closure of the polynomials in $A,B$ on the cut.

\section{Approximation and the Fourier lemma}\label{sec:approx}

\subsection{Polynomial approximation}\label{subsec:polynomials}
Take $p=1$ and $\dd\mu=|W|\sin\theta\dd s\dd\theta$ in \S\ref{subsec:quotient}. Since $B$ is bounded, we can pass to the limit in \eqref{eq:tests} to obtain
\[
    L_\Gamma(W,BP(w,B))=0
    \qquad\text{for every polynomial }P.
\]
In the flat model $w=s$ and $B=u$. For $k\ge1$, \eqref{eq:goal} then follows from the Weierstrass approximation theorem applied to $\phi(s)$ on $I$. For the rescaled metric, $(w,B)$ is close to $(s,u)$ in $C^1(K)$. We show that we can still recover $s,u$ as uniform limits of polynomials in $w,B$.

\begin{lemma}\label{lem:approx}
Let $I$ be a compact real interval, $K=I\times\overline{\D}$, and let $F=(F_1,F_2)\colon K\to\mathbb C^2$ be holomorphic in $u$ and sufficiently close to the identity in $C^1(K)$. Then every continuous function on $K$ holomorphic in $u$ is a uniform limit of polynomials $P(F_1,F_2)$.
\end{lemma}

\begin{proof}
Write $F(s,u)=(s,u)+E(s,u)$ and use the maximum norm on $\mathbb C^2$. Since $K$ is convex, the Lipschitz constant $\delta$ of $E$ is bounded by $\|DE\|_{L^\infty(K)}$.

Let $\mathcal A$ be the uniform closure of the polynomials in $F_1,F_2$. We recover $s,u$ by iteration. Given $p,q\in\mathcal A$ with $\|(p,q)-(s,u)\|_\infty\le r$, the natural next approximation is $F-E(p,q)$. But $p$ may be complex and $q$ may lie outside the unit disc. We therefore smooth $E$ in the real variable at scale $r>0$ and shrink the disc variable. Extending $E$ constantly past the endpoints of $I$, put
\[
    G_r(p,q)=\frac1{r\sqrt\pi}\int_{\R} e^{-(p-y)^2/r^2}
          E\left(y,\frac{q}{1+2r}\right)\dd y .
\]
The Gaussian decays uniformly as $|y|\to\infty$ for $p$ in compact sets, so $G_r$ is holomorphic for $p\in\mathbb C$, $|q|<1+2r$. Since $\|q\|_\infty\le1+r$, its Taylor series converges uniformly on the range of $(p,q)$. Thus both components of $G_r(p,q)$ belong to $\mathcal A$.

The normalized Gaussian has integral one even for complex $p$ by analytic continuation. Since $|\Im p|\le r$, its absolute value is at most $e$ times the real Gaussian centered at $\Re p$. Using $|y-s|\le |y-\Re p|+r$ and $|q/(1+2r)-u|\le3r$, we obtain
\[
    \|F-G_r(p,q)-(s,u)\|_\infty
    =\|E(s,u)-G_r(p,q)\|_\infty
    \le e\delta\left(4+\frac1{\sqrt\pi}\right)r.
\]
For sufficiently small $\delta$ the new error is at most $r/2$. Starting with $(p,q)=F$ and halving $r$ at each step gives $s,u\in\mathcal A$.

Finally, for a continuous function $H$ on $K$ holomorphic in $u$, expand $H(s,\rho u)$ in powers of $u$ for fixed $0<\rho<1$. The series converges uniformly on $K$ and its continuous coefficients can be approximated by polynomials in $s$. Letting $\rho\uparrow1$ gives $H\in\mathcal A$.
\end{proof}

By \S\ref{subsec:tangency}, $\Phi=(w,B)$ satisfies the hypotheses of Lemma~\ref{lem:approx} for small $\eps$. Thus every continuous function $H$ on $K$ holomorphic in $u$ is a uniform limit of polynomials in $w,B$. By \eqref{eq:divided}, its restriction to $u=e^{2\i\theta}$ is also an $L^p(\mu)$ limit of polynomials in $A,B$ for every finite positive measure $\mu$ on $I\times(0,\pi)$ and $1\le p<\infty$.

\subsection{Completion of the proof for functions}\label{subsec:functions}
\begin{proof}[Proof of Lemma~\ref{lem:moments}]
On the cut write $B(s,u)=u\,b(s,u)$. Since $\langle B\rangle=0$, we have $B(s,0)=0$, so $b$ is holomorphic in $u$. On $|u|=1$, $|b-1|=|B-u|$ is small, hence $b$ is uniformly close to $1$ on $K$ by the maximum principle. For $k\ge1$ write
\[
    \phi(s)u^k=B(s,u)\,\frac{\phi(s)u^{k-1}}{b(s,u)}.
\]
The second factor is a uniform limit on $K$ of polynomials in $w,B$. Passing to the limit in $L_\Gamma(W,BP(w,B))=0$ by \eqref{eq:weighted} gives \eqref{eq:goal} for $k\ge1$. Complex conjugation gives the negative modes since $W$ is real.
\end{proof}

\begin{samepage}
\begin{proof}[Proof of Theorem~\ref{thm:local}]
Fix $k\ne0$ and vary $\phi$ in \eqref{eq:goal}. By Lemma~\ref{lem:moments} the corresponding Fourier coefficient of $W(s,\theta)\sin\theta$ vanishes for almost every $s$. We may take the same exceptional set for all $k\ne0$. By \eqref{eq:weighted} and Fourier uniqueness,
\[
    W(s,\theta)\sin\theta=c(s)\quad\text{a.e.},\qquad c\in L^1(I).
\]
We need not determine $c(s)$. Take $\psi\in C_0^\infty(U)$, extend it by zero to $D_2$ and use Lemma~\ref{lem:means} to choose an even first integral $H$ with $\langle H\rangle=\psi$ on $D_1$. By \eqref{eq:flux} and evenness,
\[
    \pi\int_U f\psi\dd V_g=L_\Gamma(W,H)
    =\int_I c(s)\int_0^\pi H(\Gamma(s),v)\dd\theta\dd s
    =\pi\int_I c(s)\psi(\Gamma(s))\dd s=0,
\]
since $\psi$ vanishes on $\Gamma$. Thus $f=0$ almost everywhere in $U$.
\end{proof}
\end{samepage}

\subsection{Approximation of higher angular modes}\label{subsec:traces}
For an $m$-tensor $f$, the modes of $\widehat f$ are among $-m,-m+2,\ldots,m$. We therefore choose tests $h$ with modes $m+2,m+4,\ldots$ so that $\widehat f h$ has only strictly positive even modes. The rigidity argument in Section~\ref{sec:rigidity} also requires odd tests. To treat both parities, we take an odd square root of $B$.

In the isothermal frame write
\[
    B(z,\nu)=\nu c(z,\nu),\qquad
    \beta(z,v)=e^{\i\varphi}\sqrt{c(z,\nu)},\qquad
    \nu=e^{2\i\varphi}.
\]
As in \S\ref{subsec:functions}, Lemma~\ref{lem:AB} and the maximum principle show that $c$ is holomorphic in $\nu$ and uniformly close to $1$ on the closed disc. We take the square root close to $1$. Along each geodesic $\beta$ is a continuous square root of a nonzero constant, hence is constant. Thus $\beta$ is a first integral with modes $1,3,\ldots$.

\begin{lemma}[Approximation on the cut]\label{lem:traces}
Let $\mu$ be any finite positive measure on $I\times(0,\pi)$ and $1\le p<\infty$. For every integer $n\ge0$ and every $\phi\in C(I)$,
\begin{equation}\label{eq:target}
    \phi(s)e^{\i n\theta}
\end{equation}
is an $L^p(\mu)$ limit of traces of first integrals $\beta^nP(A,B)$, where $P$ is a polynomial. These first integrals have only modes $n,n+2,\ldots$.
\end{lemma}

\begin{proof}
On the cut $\beta=e^{\i\theta}\sqrt{b(s,u)}$, with $b$ as in \S\ref{subsec:functions}. Indeed, $(e^{-\i\theta}\beta)^2=b(s,u)$ and $e^{-\i\theta}\beta$ is close to $1$ since $\varphi-\theta=\arg\dot\Gamma(s)=O(\eps)$. By \S\ref{subsec:polynomials}, $\phi(s)/b(s,u)^{n/2}$ is an $L^p(\mu)$ limit of polynomials in $A,B$. Multiplication by $\beta^n$ gives \eqref{eq:target}. The assertion about modes follows by adding Fourier indices.
\end{proof}

\subsection{A Fourier lemma on a geodesic cut}
For tensors we need to know what remains when the tests start at a higher frequency. The following lemma concerns only the dependence on direction at the cut.

\begin{lemma}[Fourier lemma]\label{lem:fourier}
Let $m\ge0$ be an integer and let $W$ be real with $W\sin\theta\in L^1(I\times(0,\pi))$. Suppose that
\begin{equation}\label{eq:cuttest}
  L_\Gamma(W,h)=0
\end{equation}
for all first integrals $h$ with modes $m+2,m+4,\ldots$. Then for almost every $s$,
\begin{equation}\label{eq:cutpoly}
    W(s,\theta)\sin\theta=e^{-\i m\theta}P_s(e^{2\i\theta}),
        \qquad \deg P_s\le m,
\end{equation}
for almost every $\theta$. At each such $s$ for which $W(s,\cdot)\in L^1(0,\pi)$, $W$ vanishes if $m=0$ and otherwise is the restriction of a homogeneous polynomial of degree $m-1$ in $v$. For bounded continuous $W$ on the open rectangle the conclusions hold pointwise.
\end{lemma}

\begin{proof}
By Lemma~\ref{lem:traces} in $L^1(|W|\sin\theta\dd s\dd\theta)$, \eqref{eq:cuttest} holds with $h$ replaced by $\phi(s)e^{\i n\theta}$ for $n=m+2,m+4,\ldots$. Since $\phi$ is arbitrary and $W$ is real, for almost every $s$ the function $W(s,\theta)\sin\theta$ pairs to zero with $e^{\pm\i n\theta}$ for all such $n$. Set
\[
    F_s(\theta)=e^{\i m\theta}W(s,\theta)\sin\theta,\qquad
    \widehat F_s(k)=\frac1\pi\int_0^\pi
       W(s,\theta)\sin\theta\,e^{\i(m-2k)\theta}\dd\theta.
\]
Thus the Fourier coefficients of $F_s$ in the system $e^{2\i k\theta}$ vanish for $k<0$ or $k>m$. By Fourier uniqueness, $F_s$ is a polynomial in $u=e^{2\i\theta}$ of degree at most $m$, which gives \eqref{eq:cutpoly}.

If $W(s,\cdot)$ is integrable, then $P_s(1)=0$, since otherwise $|W|$ grows like $1/\theta$ near zero. For $m=0$ this gives $W=0$. For $m\ge1$ divide by $\sin\theta=e^{-\i\theta}(u-1)/(2\i)$. The remaining modes are $2j-(m-1)$ for $0\le j\le m-1$. In the cut frame they are the restrictions of $(v_1+\i v_2)^j(v_1-\i v_2)^{m-1-j}$. For bounded continuous $W$ the Fourier coefficients are continuous in $s$ by dominated convergence, giving the pointwise assertion.
\end{proof}

In particular, under the additional assumption $W(s,\cdot)\in L^1(0,\pi)$, $W$ is independent of direction for $m=1$ and is a linear combination of $\cos\theta$ and $\sin\theta$ for $m=2$.

\section{A second proof by varying the cut}\label{sec:fan}

We give a second proof of Theorem~\ref{thm:local}. In the first proof we kept $\Gamma$ fixed and varied the angular mean of a first integral to test $f$ against arbitrary functions in $U$. We now move the cut through each point of $U$. This allows us to determine the integral of $f$ up to that point and then differentiate along the geodesic.

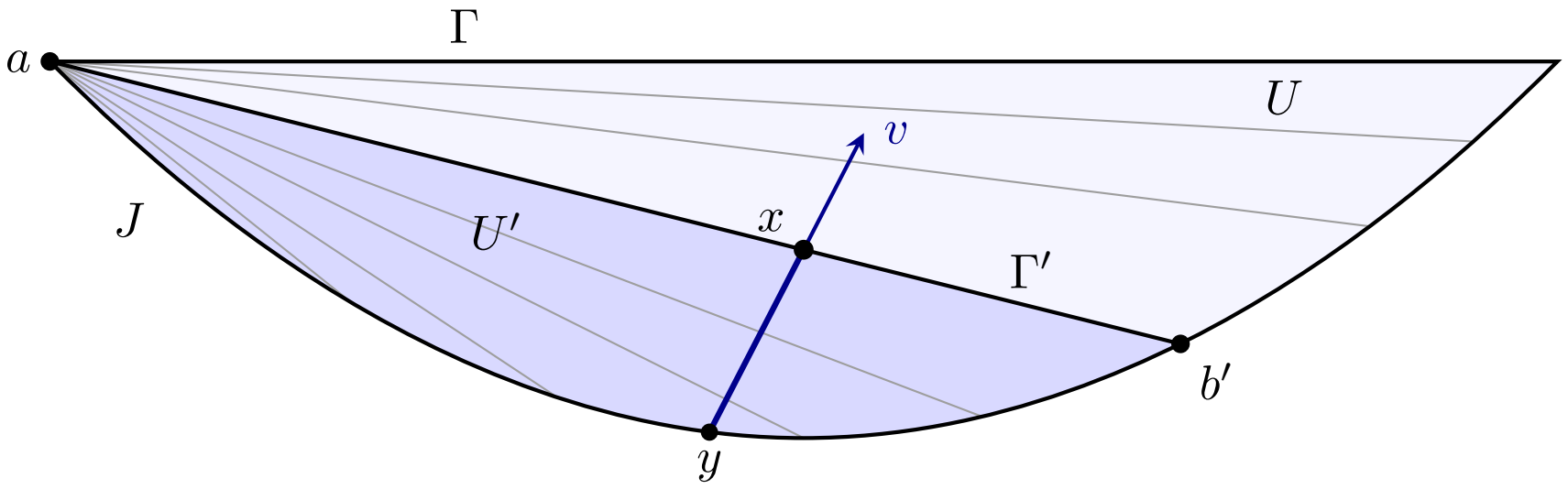
\begin{figure}[!ht]
\centering
\begin{tikzpicture}[scale=1.36,font=\small,>=stealth]
  \coordinate (a) at (-4,2);
  \coordinate (b) at (2,.5);
  \coordinate (x) at (0,1);
  \fill[blue!4] (a) -- (4,2) parabola bend (0,0) (a) -- cycle;
  \fill[blue!15] (a) -- (b) parabola bend (0,0) (a) -- cycle;
  \foreach \t in {-2.4,-1.3,0,.95,3,3.55}
    \draw[black!38] (a) -- (\t,{\t*\t/8});
  \draw[thick] (a) parabola bend (0,0) (4,2) -- (a);
  \draw[thick] (a) -- (b);
  \node[above] at (-1.8,2) {$\Gamma$};
  \node at (2.55,1.81) {$U$};
  \node at (-1.63,1.1) {$U'$};
  \node[above] at (1.21,.6975) {$\Gamma'$};
  \node at (-3.58,1.16) {$J$};
  \fill (a) circle (1.4pt) node[left] {$a$};
  \fill (b) circle (1.4pt) node[below right] {$b'$};
  \draw[very thick,blue!55!black] (-.5,.03125) -- (x);
  \draw[thick,blue!55!black,->] (x) -- (.32,1.62) node[right] {$v$};
  \fill (-.5,.03125) circle (1.3pt) node[below] {$y$};
  \fill (x) circle (1.5pt) node[above left] {$x$};
\end{tikzpicture}
\caption{The fan of cuts from $a$. The cut $\Gamma'$ through $x$ ends at $b'$ and bounds the darker cap $U'$. For $v$ pointing out of $U'$, $W(x,v)$ is the integral along the blue segment from $y$ to $x$.}
\label{fig:fan}
\end{figure}

Fix the left endpoint $a$ of $J$ and join it to each other point of $J$ by a geodesic (Figure~\ref{fig:fan}). These cuts fill $U$. Indeed, the geodesic from $a$ through an interior point cannot meet the upper chord again, so it exits through $J$. Each cut $\Gamma'$ bounds a smaller cap $U'$ with a subarc of $J$. All chords with both endpoints on this subarc are among the observed chords. The preceding lemmas apply uniformly by centering the isothermal chart at $a$, rotating to the boundary tangent and rescaling by the length of the subarc as in Section~\ref{sec:cap}. In these coordinates $s=0$ at $a$ on each cut. The estimates use only that the center lies on the arc.

We extend the notation $W$ of Section~\ref{sec:cap} to points in the interior. On almost every oriented chord of $U$ let $W(x,v)$ be the integral of $f$ from the initial endpoint to $x$ if that endpoint lies on $J$. If the terminal endpoint lies on $J$, take minus the integral from $x$ to that endpoint. The two prescriptions agree on observed chords since their integrals vanish. Thus $W$ solves the transport equation
\[
    G_gW=f,
\]
where $G_g$ generates the unit-speed geodesic flow. Along almost every chord, $W$ is absolutely continuous and vanishes at each endpoint on $J$. Reversing the chord gives $W(x,-v)=-W(x,v)$. Moreover, $W\in L^1(SU)$ by Santal\'o's formula, since on each such chord $|W|$ is bounded by the integral of $|f|$ and the chord lengths are uniformly bounded.

On $\Gamma'$ take $v$ pointing out of $U'$. In the cut coordinates we write $W(s,\theta)=W(\Gamma'(s),v)$. The exceptional set of chords has measure zero in the coordinates of each cut, since the geodesic flow induces a local diffeomorphism between transverse sections. By Lemma~\ref{lem:flux}, $L_{\Gamma'}(W,h)=0$ for every even first integral $h$ with zero angular mean throughout $U'$. Lemma~\ref{lem:fourier} with $m=0$ therefore gives, for almost every $x$ on $\Gamma'$,
\[
    W(x,v)\sin\theta=c(x)\quad\text{for almost every }\theta\in(0,\pi).
\]
Here $\theta$ is measured from the tangent to $\Gamma'$ directed away from $a$. Since the cuts are radial segments in geodesic polar coordinates about $a$, Fubini gives this identity for almost every $x\in U$. We use throughout the representative of $W$ defined by integration along the chords.

On a fixed cut the flux estimate \eqref{eq:weighted} controls only $W\sin\theta$. In the interior, however, $W\in L^1(SU)$ gives $W(x,\cdot)\in L^1(S_xM)$ for almost every $x$. Since $1/\sin\theta$ is not integrable at zero, $c(x)=0$. Thus $W$ vanishes on the outward semicircle and by oddness on the full circle, almost everywhere. The transport equation now gives $f=G_gW=0$, proving Theorem~\ref{thm:local} again. \qed

\section{Symmetric tensors}\label{sec:tensors}

We now prove Theorem~\ref{thm:tensors}. For a tensor the partial integral $W$ need no longer vanish. We will show that its dependence on the direction is polynomial of degree one less than the rank of the tensor. This polynomial determines the potential.

Recall that for a smooth symmetric $(m-1)$-tensor $k$ we have
\begin{equation}\label{eq:potential}
    \widehat{\mathrm{d}^s k}=G_g\widehat k,
\end{equation}
where $G_g$ generates the unit-speed geodesic flow. Indeed, $\dot\gamma$ is parallel along $\gamma$. Thus the integral of $\mathrm{d}^s k$ is the difference of the endpoint values of $\widehat k$. In particular, if $k$ vanishes on $J$, all integrals over the observed chords vanish, regardless of the values of $k$ on $\Gamma$.

For $m=2$, $k$ is a one-form and $(\mathrm{d}^s k)_{ij}=(\nabla_i k_j+\nabla_j k_i)/2$. The boundary condition means that the entire covector vanishes on $J$. For $L^1$ tensors of any rank, extend both $f$ and $k$ by zero outside $U$ in $D_1$, denoting the extensions by $\widetilde f,\widetilde k$. The weak form of \eqref{eq:gauge} is
\begin{equation}\label{eq:weakgauge}
    \mathrm{d}^s\widetilde k=\widetilde f
       \quad\text{in }\mathcal D'(D_1\setminus\Gamma).
\end{equation}
Thus the equation holds across the interior of $J$ without a boundary term. The closed cut $\Gamma$ is excluded.

\subsection{The transport equation}
As in Section~\ref{sec:cap}, we work with the rescaled metric. Constant rescaling preserves the connection and multiplies $X_{g,m} f$ by a constant. Assume the known integrals vanish and take $f$ real. Define $W$ as in Section~\ref{sec:fan}, integrating $\widehat f$ along oriented chords. The same estimate gives $W\in L^1(SU)$. Along almost every chord, $W$ solves the transport equation $G_gW=\widehat f$ and vanishes at each endpoint on $J$. Since reversing the direction multiplies $\widehat f$ by $(-1)^m$, we have
\[
    W(x,-v)=(-1)^{m-1}W(x,v).
\]

If \eqref{eq:gauge} holds, we expect $W=\widehat k$. For $m=2$ this means that $W$ is linear in $v$. In general we must show that $W$ is the restriction to the unit circle of a homogeneous polynomial of degree $m-1$. We do this by bounding its angular Fourier modes.

\subsection{Angular dependence of the solution}
For each cut $\Gamma'$ in the fan of Section~\ref{sec:fan}, orient the crossing rays outward from $U'$. Then $W$ at the crossing is the integral from the true arc to the cut. For any first integral $h$ over $\overline{U'}$ with modes $m+2,m+4,\ldots$, the product $\widehat f h$ has only strictly positive even modes, since $\widehat f$ has modes $-m,-m+2,\ldots,m$. Integrating first over directions and then along chords as in Lemma~\ref{lem:flux} gives
\[
  0=\int_{SU'}\widehat f h\dd\Sigma
    =2L_{\Gamma'}(W,h).
\]
The observed chords contribute zero and the two orientations of a crossing contribute equally. The analogue of \eqref{eq:weighted} with $|\widehat f|$ gives the required weighted integrability.

Lemma~\ref{lem:fourier} gives \eqref{eq:cutpoly} for $W$ at almost every point of each cut. As in Section~\ref{sec:fan}, for almost every $q\in U$ we have both \eqref{eq:cutpoly} and $W(q,\cdot)\in L^1(S_qM)$. Lemma~\ref{lem:fourier} now gives a homogeneous polynomial of degree $m-1$ on the outward semicircle, hence on the full circle by parity.

\subsection{The potential}
By polarization $W=\widehat k$ for a symmetric $(m-1)$-tensor $k$. Its coefficients are integrable since they are linear combinations of finitely many angular Fourier coefficients of $W$.

Extend $W$ by zero across $J$. Since $W$ vanishes at the endpoints on $J$, the extension $\widetilde W$ is absolutely continuous across $J$ along almost every geodesic. Thus $G_g\widetilde W=\widehat{\widetilde f}$ in distributions over $D_1\setminus\Gamma$, by Fubini in flow coordinates. Identity \eqref{eq:potential} holds also for distributional tensors, by approximation in local coordinates. Applying it to $\widetilde k$ and polarizing gives \eqref{eq:weakgauge}. Conversely, \eqref{eq:weakgauge} gives the same transport equation for $\widehat{\widetilde k}$. In flow coordinates this is an ordinary weak derivative in the time variable. On almost every observed chord the absolutely continuous representative is zero just beyond both endpoints, proving $X_{g,m} f=0$.

Finally, suppose $f$ is smooth up to the boundary. For directions in a fixed small cone about the upward vertical, the backward ray from any point of $\overline U$ reaches $J$ transversely without crossing $\Gamma$ first. Indeed, both boundary graphs have slope $O(\eps)$ and, as $\eps\to0$, the geodesics converge in $C^\infty$ on bounded time intervals to the corresponding straight lines. The backward hitting time is smooth up to the corners by extending $J$ past its endpoints and applying the implicit function theorem. In these directions the integral defining $W$ is smooth up to $\overline U$ and vanishes on $J$. Choose $m$ distinct angles in this cone for which $W=\widehat k$ almost everywhere in $x$, by Fubini. The values in these directions determine the $m$ coefficients of $k$ by polynomial interpolation. Thus $k$ is smooth up to $\overline U$ and vanishes on $J$, completing the proof of Theorem~\ref{thm:tensors}. \qed


\section{Local boundary rigidity}\label{sec:rigidity}

To prove Theorem~\ref{thm:rigidity}, we compare geodesics of the two metrics. We can pair the rays by requiring that they start at the same boundary point and make the same angle with the boundary. To pair \emph{points}, however, we have to show that rays through one point for the first metric still pass through a common point for the second. We prove this first on a single cut and then vary the cut as in Section~\ref{sec:fan}.

We perform the rescaling used to construct the first integrals separately for each metric.

\subsection{Which rays cross the cut?}\label{subsec:crossing}
By strict convexity, sufficiently close boundary points near $p$ are joined by a unique minimizing geodesic lying in the interior except at its endpoints. Since these chords approach tangency as their endpoints coalesce, the local lens data near tangency determine the boundary distances near $(p,p)$.

We use the common boundary arclength coordinate $x$, determined up to translation and orientation by the boundary distances. We identify boundary points with their arclength coordinates. In both isothermal charts we choose the positive boundary tangent at $p$ to point to the right and the inward normal to point upwards. Thus the angular Fourier modes for both metrics are taken with respect to the orientation given by the positive tangent followed by the inward normal. Measure the incoming $g_j$-angle $\alpha\in(0,\pi)$ from the positive tangent towards the inward normal. By a well-known first variation argument \cite{Michel}, the chord from $x$ to $y$ has the same initial angle for both metrics,
\begin{equation}\label{eq:inangle}
    \cos\alpha(x,y)=-\partial_x d_j(x,y),\qquad x\ne y .
\end{equation}
Fix a sufficiently short arc $J=[a,b]$ with $p\in(a,b)$. Let $\Gamma_j$ be the cut from $a$ to $b$ and $U_j$ the cap it bounds with $J$. Both cuts have common length $L=d_1(a,b)=d_2(a,b)$.

We parametrize the rays entering the caps through the interior of $J$ by
\[
    (x,\alpha)\in \mathcal B=(a,b)\times(0,\pi).
\]
By \eqref{eq:inangle}, the subset $\mathcal R\subset \mathcal B$ corresponding to rays returning to the interior of $J$ is the same for both metrics. On this set we know the reversal map
\[
  \iota\big(x,\alpha(x,y)\big)=\big(y,\alpha(y,x)\big).
\]
In other words, the two metrics have the same scattering relation on the returning chords. This is precisely what will allow us to cancel their contributions in Lemma~\ref{lem:mixed}.

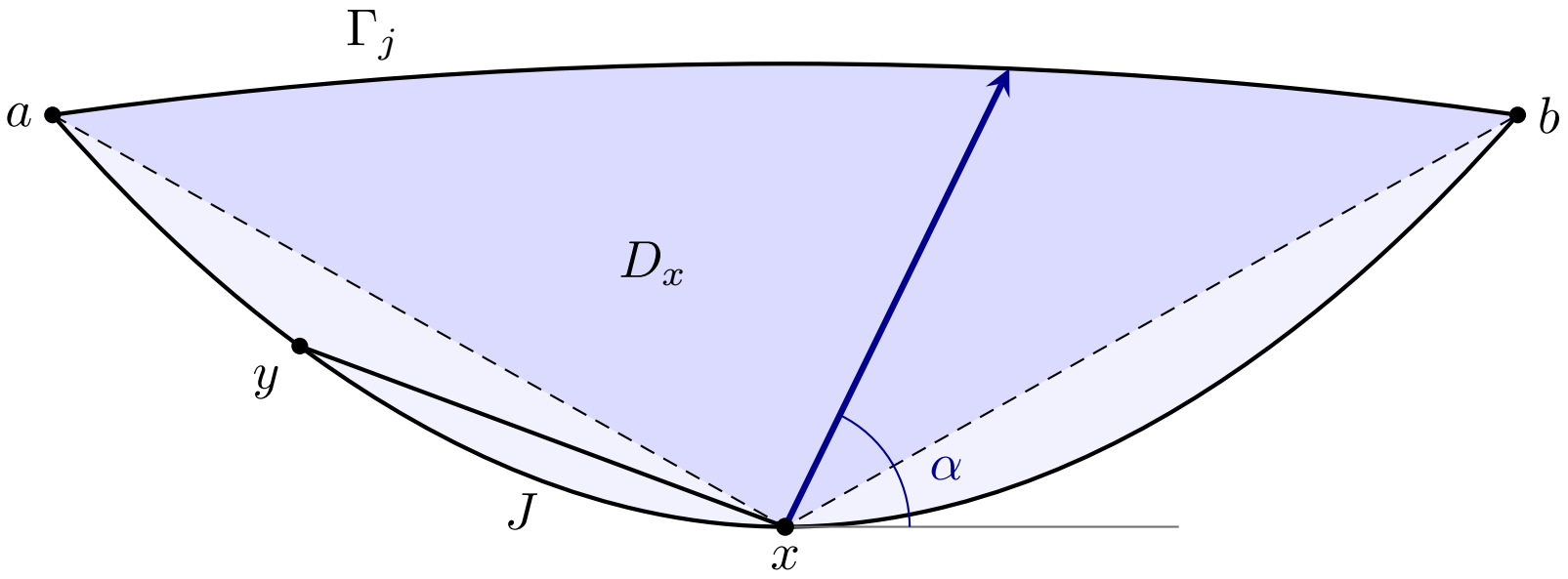
\begin{figure}[!ht]
\centering
\begin{tikzpicture}[scale=1.24,font=\small,>=stealth]
  \fill[blue!5] (-4,2.25) parabola bend (0,2.53) (4,2.25)
    parabola bend (0,0) (-4,2.25) -- cycle;
  \fill[blue!14] (0,0) -- (-4,2.25) parabola bend (0,2.53) (4,2.25) -- cycle;
  \draw[thick] (-4,2.25) parabola bend (0,0) (4,2.25);
  \draw[thick] (-4,2.25) parabola bend (0,2.53) (4,2.25);
  \draw[densely dashed] (-4,2.25)--(0,0)--(4,2.25);
  \draw[black!55,thin] (0,0)--(2.15,0);
  \draw[thick] (0,0)--(-2.65,.98754);
  \draw[very thick,blue!55!black,->] (0,0)--(1.22407,2.50378);
  \draw[blue!55!black] (.68,0) arc (0:63.95:.68);
  \node[blue!55!black] at (.88,.32) {$\alpha$};
  \node at (-.72,1.44) {$D_x$};
  \node[above] at (-2.25,2.4414) {$\Gamma_j$};
  \node[below] at (-1.44,.292) {$J$};
  \fill (-4,2.25) circle (1.3pt) node[left] {$a$};
  \fill (4,2.25) circle (1.3pt) node[right] {$b$};
  \fill (0,0) circle (1.4pt) node[below] {$x$};
  \fill (-2.65,.98754) circle (1.3pt) node[below left] {$y$};
\end{tikzpicture}
\caption{The chord from $x$ to $y$ returns to $J$. The dashed rays to the endpoints of $J$ bound the sector of directions crossing the cut. The blue ray and its partner enter at the same point $x$ and at the same angle $\alpha$.}
\label{fig:crossing}
\end{figure}

The remaining rays cross the cut, apart from the two rays from each $x$ to the corners. More explicitly, the crossing set is
\[
 D=\{(x,\alpha):a<x<b,\ \alpha\in D_x\},\qquad
 D_x=\big(\alpha(x,b),\alpha(x,a)\big).
\]
Indeed, on either side of $x$ the angle $\alpha(x,y)$ varies continuously and injectively with $y$ and tends to $0$ or $\pi$ as $y$ tends to $x$. The two corner rays therefore delimit $D_x$ (Figure~\ref{fig:crossing}). In particular we know which rays cross the cuts even though the data give neither crossing point.

Parametrize each cut by arclength $s_j$ from $a$ and measure the outgoing angle $\theta_j$ from the forward cut tangent towards the exterior of the cap. Following a crossing ray to the cut defines
\[
 P_j:D\longrightarrow Q=(0,L)\times(0,\pi),\qquad
 (x,\alpha)\longmapsto (s_j,\theta_j).
\]
These maps are diffeomorphisms. To invert $P_j$, follow the ray backwards. It must reach the arc since it cannot meet the cut a second time, even at a corner. All hits are transverse by strict convexity at the arc and geodesic uniqueness at the cut.

The flux measures on $\mathcal B$ and $Q$ are $\mathrm d\mu=\sin\alpha\dd x\dd\alpha$ and $\mathrm d\lambda=\sin\theta\dd s\dd\theta$, respectively. By Liouville's theorem, the geodesic flow preserves the flux measure on transverse sections. Thus $P_j$ takes $\mu|_D$ to $\lambda$. Since reversal of velocity also preserves the flux measure, $\iota^*\mathrm d\mu=\mathrm d\mu$ on $\mathcal R$. In Lemma~\ref{lem:mixed} we use invariance under reversal to eliminate the returning chords, and in Lemma~\ref{lem:incidence} we use invariance of the flux measure under $P_j$ to transfer the resulting integral identity to the cuts.

\subsection{A mixed integral identity}
We want to compare the points where corresponding rays meet the two cuts. To this end, we take a first integral $h_j$ for each metric $g_j$, with angular modes as in Lemma~\ref{lem:mixed} below.

To motivate the choice of modes, suppose first that $g_1=g_2$. On the common cut we have
\[
    \int_0^\pi h_1(s,\theta)h_2(s,\theta)\sin\theta\dd\theta=0
\]
for every $s$, since the integrand has only strictly positive even Fourier modes due to the properties of $h_j$ and the presence of $\sin\theta$ there. Integrating in $s$ and pulling back by the common map $P_1=P_2$ gives \eqref{eq:mixed}.

For different metrics we do not yet know how the points and directions on the two cuts correspond. At the entrance, however, we have a common point $x$ and a common angle $\alpha$. We can therefore repeat the Fourier argument there, provided we integrate over \emph{all} incoming directions. Only the directions in $D_x$ lead to the cut. We choose $h_1$ odd and $h_2$ even in the velocity variable so that reversing the returning chords changes the sign of $h_1h_2$. The odd modes of $h_1$ start at $3$ so that multiplying $h_1h_2$ by $\sin\alpha$ cannot introduce a zero mode.

\begin{lemma}[Mixed integral identity]\label{lem:mixed}
Let $h_j$ be continuous first integrals on the unit bundles over $\overline U_j$ for $g_j$, respectively. Suppose $h_1$ has only modes $3,5,\ldots$ and $h_2$ has only modes $0,2,\ldots$. Then, evaluating both at the entrance,
\begin{equation}\label{eq:mixed}
    \int_D h_1(x,\alpha)h_2(x,\alpha)\dd\mu=0.
\end{equation}
\end{lemma}

\begin{proof}
With the orientations chosen in \S\ref{subsec:crossing}, both $\alpha$ and $\theta_j$ are measured counterclockwise.

For each fixed $x$, $h_1\sin\alpha$ has only modes $2,4,\ldots$, while $\overline{h_2}$ has only modes $0,-2,-4,\ldots$. Since the functions $e^{2\i k\alpha}$, $k\in\mathbb Z$, are orthogonal on $(0,\pi)$, we have
\[
    \int_0^\pi h_1h_2\sin\alpha\dd\alpha
    =\big(h_1\sin\alpha,\overline{h_2}\big)_{L^2(0,\pi)}=0.
\]
Integrating in $x$ gives $\int_{\mathcal B} h_1h_2\dd\mu=0$.

Now consider the returning chords from $x$ to $y$ for the two metrics. By \eqref{eq:inangle}, they have the same initial angle at $x$, and their reversals have the same initial angle at $y$. Let $v_j$ and $w_j$ be the initial and terminal velocities of the $g_j$-chord. Since $h_j$ is a first integral, $h_j(x,v_j)=h_j(y,w_j)$. The reversed chord starts at $y$ with velocity $-w_j$, so by parity
\[
   h_1(y,-w_1)=-h_1(x,v_1),\qquad h_2(y,-w_2)=h_2(x,v_2).
\]
Thus $(h_1h_2)\circ\iota=-h_1h_2$. Since $\iota$ preserves $\mu$, the contributions at $x$ and $y$ cancel in the integral over $\mathcal R$. The integral over returning directions alone need not vanish at a fixed $x$.

Subtracting the integral over $\mathcal R$ from that over $\mathcal B$ gives \eqref{eq:mixed}, since the corner rays have measure zero.
\end{proof}

\subsection{Preservation of incidence}
The boundary data determine the set $D$ of initial points and directions $(x,\alpha)$ of rays crossing the cut. Do they also determine which rays cross it at the same point? For $0<s<L$, let
\[
    \mathcal P_j(s)=P_j^{-1}\big(\{s\}\times(0,\pi)\big).
\]
This curve in $D$ represents the pencil of rays from $J$ through $\Gamma_j(s)$. Since $P_j$ is a diffeomorphism, the curves $\mathcal P_j(s)$ foliate $D$. We answer the question by showing that the two metrics induce the same foliation.

Write $(s,\theta)=(s_1,\theta_1)$ and set
\[
      (S(s,\theta),\Theta(s,\theta))=P_2P_1^{-1}(s,\theta).
\]
As $\theta$ varies with $s$ fixed, the rays in $\mathcal P_1(s)$ meet $\Gamma_1$ at $q_1=\Gamma_1(s)$, while their partners meet $\Gamma_2$ at arclengths $S(s,\theta)$. To show that these arclengths coincide, we use the second first integral in \eqref{eq:mixed} to approximate arclength on $\Gamma_2$.

\begin{lemma}[Preservation of incidence]\label{lem:incidence}
The function $S(s,\theta)$ is independent of $\theta$. The pencils through $q_1$ and $q_2=\Gamma_2(S(s))$ have the same initial points and directions, i.e., $\mathcal P_1(s)=\mathcal P_2(S(s))$.
\end{lemma}

\begin{proof}
We apply Lemmas~\ref{lem:traces} and~\ref{lem:fourier} on the two caps using separate isothermal coordinates. Returning to the original arclength from $a$ amounts to an affine change of the cut parameter. It preserves the approximation assertions and multiplies the flux measure by a constant. All comparisons use the original metrics.

Fix $h_1$ as in Lemma~\ref{lem:mixed}. By Lemma~\ref{lem:traces} with $n=0$ and $p=1$, there are even first integrals $h_{2,k}$ with nonnegative modes whose traces on the second cut converge to $s_2$ in $L^1(Q,\mathrm d\lambda)$. Denote the traces on the respective cuts by $h_1^\Gamma,h_{2,k}^\Gamma$. By invariance,
\[
   0=\int_D (h_1^\Gamma\circ P_1)(h_{2,k}^\Gamma\circ P_2)\dd\mu .
\]
Since $P_2$ takes $\mu|_D$ to $\lambda$, replacing $h_{2,k}^\Gamma$ by $s_2$ changes this integral by at most $\|h_1\|_\infty\|h_{2,k}^\Gamma-s_2\|_{L^1(Q,\mathrm d\lambda)}$. In particular, we need no control of the approximating sequence on the returning chords, which have already canceled. Passing to the limit and using $P_1$ gives
\begin{equation}\label{eq:incidence}
  L_{\Gamma_1}(S,h_1)
    =\int_0^L\int_0^\pi S(s,\theta)h_1^\Gamma(s,\theta)
              \sin\theta\dd\theta\dd s=0.
\end{equation}
This is precisely \eqref{eq:cuttest} for the first metric with $m=1$. Since $S$ is real, continuous on $Q$ and bounded between $0$ and $L$, the pointwise conclusion of Lemma~\ref{lem:fourier} gives $S(s,\theta)=S(s)$ throughout $Q$. Thus $\mathcal P_1(s)\subset\mathcal P_2(S(s))$. Interchanging the metrics gives the reverse inclusion.
\end{proof}

\begin{figure}[!ht]
\centering
\begin{tikzpicture}[scale=1.11,font=\small,line cap=round]
  \foreach \j/\offset/\bendfactor in {1/0/0,2/6.75/.18}{
    \begin{scope}[shift={(\offset,0)}]
      \pgfmathsetmacro{\topht}{1.6224+\bendfactor*1.6224*1.6224}
      \fill[blue!6] (-2.6,1.6224) parabola bend (0,0) (2.6,1.6224)
        -- plot[domain=2.6:-2.6,samples=51]
        (\x,{1.6224+\bendfactor*(1.6224-.24*\x*\x)^2}) -- cycle;
      \draw[thick] (-2.6,1.6224) parabola bend (0,0) (2.6,1.6224);
      \draw[thick] plot[domain=-2.6:2.6,samples=51]
        (\x,{1.6224+\bendfactor*(1.6224-.24*\x*\x)^2});
      \foreach \u in {-2.05,-.67,.82,1.77}{
        \draw[black!50] plot[domain=0:1,samples=25,variable=\t]
          ({\u*(1-\t)},{.24*\u*\u*(1-\t)+1.6224*\t+
          \bendfactor*(.24*\u*\u*\t*(1-\t)+1.6224*\t)^2});
      }
      \draw[very thick,blue!55!black] plot[domain=0:1,samples=25,variable=\t]
        ({-1.4*(1-\t)},{.4704*(1-\t)+1.6224*\t+
        \bendfactor*(.4704*\t*(1-\t)+1.6224*\t)^2});
      \draw[thick,densely dashed] plot[domain=-2.6:1.6,samples=41]
        (\x,{.9984-.24*\x+\bendfactor*(.9984-.24*\x-.24*\x*\x)^2});
      \pgfmathsetmacro{\crossx}{-.624/(.24+1.152/1.4)}
      \pgfmathsetmacro{\crossy}{.9984-.24*\crossx}
      \fill[blue!55!black]
        (\crossx,{\crossy+\bendfactor*(\crossy-.24*\crossx*\crossx)^2})
        circle (1.6pt);
      \fill (-2.6,1.6224) circle (1.2pt) node[left] {$a$};
      \fill (2.6,1.6224) circle (1.2pt) node[right] {$b$};
      \fill[blue!55!black] (-1.4,.4704) circle (1.5pt) node[below left] {$c$};
      \fill (1.6,.6144) circle (1.4pt) node[below right] {$b'$};
      \fill (0,\topht) circle (1.7pt) node[above] {$q_{\j}$};
      \node[above] at (1.6,{1.6224+\bendfactor*1.02}) {$\Gamma_{\j}$};
    \end{scope}
  }
\end{tikzpicture}
\caption{Preservation of incidence. Match the rays by their entrance points and angles. As $c$ varies, the blue ray on the left always passes through $q_1$. Lemma~\ref{lem:incidence} shows that its partner always passes through $q_2$. Now keep $c$ fixed and move $b$ to $b'$. The dashed cuts meet the same blue rays at the marked points. The two drawings use separate coordinates.}
\label{fig:incidence}
\end{figure}
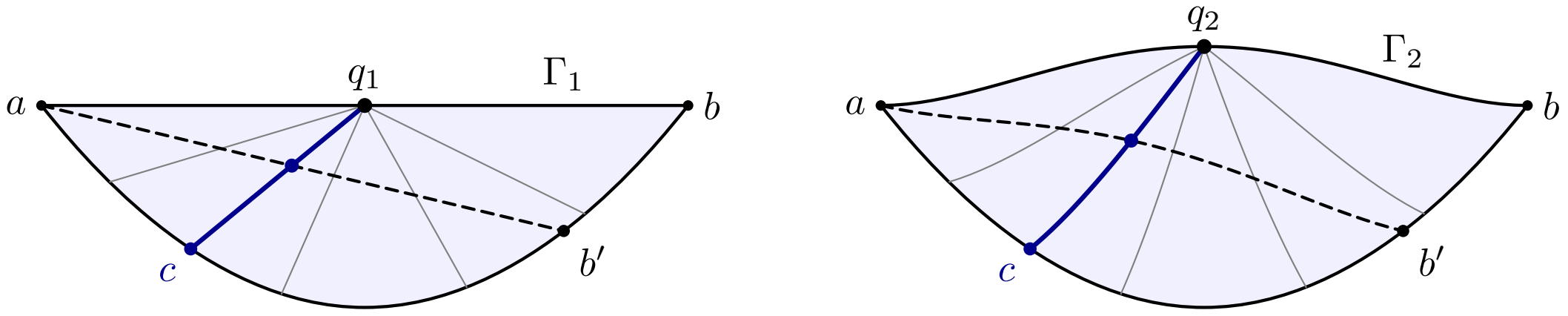

\subsection{Recovery of the metric}
\begin{proof}[Proof of Theorem~\ref{thm:rigidity}]
Fix the paired points $q_1,q_2$ of Lemma~\ref{lem:incidence} (Figure~\ref{fig:incidence}). We first show that the corresponding rays take the same time to reach these points. For $a<c<b$ put
\[
    f(c)=d_2(c,q_2)-d_1(c,q_1).
\]
The short geodesic from $c$ to $q_1$ stays in the first cap, since it stays inside the surface and cannot meet the cut twice. By equality of the pencils, the geodesics from $c$ to $q_1$ and $q_2$ have the same initial angle. Varying $c$ with \emph{both} terminal points fixed, we get $f'(c)=0$ by first variation. The two limits of this constant are
\[
   f(a)=S(s)-s,\qquad
   f(b)=(L-S(s))-(L-s)=s-S(s).
\]
They must agree. Hence $S(s)=s$, so $\mathcal P_1(s)=\mathcal P_2(s)$ with the same arclength parameter. Moreover, $f=0$, i.e.,
\begin{equation}\label{eq:partial-dist}
   d_1(c,\Gamma_1(s))=d_2(c,\Gamma_2(s)),\qquad a\le c\le b.
\end{equation}

So far we have matched the points on a single cut. To follow a ray through the cap, keep $a$ fixed and vary the other endpoint $b'\in(a,b]$. As in Section~\ref{sec:fan}, the cuts fill the caps and the argument above applies to each subarc $[a,b']$. Identify the tangent planes at $a$ by matching the positive unit tangents to $J$ and the inward unit normals. In geodesic polar coordinates about $a$ we thus have a single smooth diffeomorphism
\[
    F=\exp_a^{g_2}\circ(\exp_a^{g_1})^{-1}.
\]
Corresponding cuts have the same initial angle by \eqref{eq:inangle} and the same length. Thus $F$ maps the first fan onto the second and fixes $J$. Since $S(s)=s$ on every cut, $F$ takes each point to its partner in Lemma~\ref{lem:incidence}.

Now fix the blue ray in Figure~\ref{fig:incidence} and vary the cut. Let $q\in U_1$ lie on the cut from $a$ to $b'$. Take any unit vector $v$ at $q$ pointing out of the smaller cap. Following the geodesic backwards we reach $J$ at some $c\in(a,b')$. Denote this ray and its partner by $\gamma_1,\gamma_2$, parametrized by travel time from $c$, with $\gamma_1(t_0)=q$. For $t$ near $t_0$, the cut through $\gamma_1(t)$ still ends to the right of $c$. By Lemma~\ref{lem:incidence} applied to this cut, the geodesic from $c$ to $F(\gamma_1(t))$ has the same initial angle as $\gamma_2$. By \eqref{eq:partial-dist}, its length is $t$. Thus
\begin{equation}\label{eq:paired-rays}
    F(\gamma_1(t))=\gamma_2(t)\qquad\text{for }t\text{ near }t_0.
\end{equation}
Differentiating at $t_0$ as in Vargo \cite[Proposition~4]{Vargo_09}, we get $dF_qv=\dot\gamma_2(t_0)$. Thus $|dF_qv|_{g_2}=1$ on an open semicircle of $g_1$-unit vectors. Since the metrics are quadratic forms, $F^*g_2=g_1$ throughout $U_1$ and by continuity up to $J$. This proves the theorem near $p$.
\end{proof}

\begin{remark}
The restriction to the unit cosphere bundles of the homogeneous canonical transformation $\kappa$ of Eptaminitakis and the author \cite[Theorem~2.3 and (2.10)]{ES-Hamiltonian} matches the entrance point, the initial tangential covector and the elapsed time. In $P_2P_1^{-1}$ the times to the cuts were initially allowed to differ. Incidence and first variation gave equality of these times, even for rays with only one observed endpoint.

By \eqref{eq:paired-rays}, the point paired with $q$ by this equal-time map is $F(q)$, independently of the direction. Since $F$ is an isometry fixing $J$, $\kappa$ on the short observed chords is the cotangent lift of $F$,
\[
    \kappa(q,\xi)=\big(F(q),((dF_q)^{-1})^*\xi\big).
\]
\end{remark}

\section{Continuation along families of geodesics}\label{sec:continuation}

How far into the surface can we continue the local results? Imagine deforming a short chord into a long one through observed geodesics. At the first contact with the unknown region we would like to draw a strictly convex curve supporting that region and apply the local theorem again. Two difficulties arise. A fan of geodesics may develop caustics, and the same geodesic may touch the unknown region at several points. We construct the supporting curve using both parameters of the family of geodesics. To separate the contacts we keep track of $W$ in the linear problem and of the equal-time map $\kappa$ introduced above in the nonlinear one.

\subsection{From long rays to short chords}\label{subsec:nontrapping}
We first prove Theorems~\ref{thm:continuation} and~\ref{thm:globalrigidity}. The role of nontrapping is easy to see. Rotate the initial vector of any ray towards tangency at its base point. Every intermediate ray returns, and strict convexity makes the lengths tend to zero. Thus the family of all rays satisfies the assumptions of \S\ref{subsec:observations} with $A=\partial M$, $O=M^\circ$ and $M_0=M$.

In fact, it suffices that every inward geodesic from one boundary point $p$ returns. If trapping occurs, by compactness, there is a geodesic trapped in both time directions (take a limit of states along a forward trapped geodesic as time tends to infinity). The union $K$ of all such geodesics is compact in $M^\circ$ by strict boundary convexity. Some ray from $p$ meets $K$, by minimizing the distance from $p$ to $K$, whereas nearly tangent rays miss it. The directions at $p$ whose rays meet $K$ form a closed subset of the inward semicircle by continuity of the return time. They also form an open subset, since every intersection of a ray with a trapped geodesic is transverse. This contradicts connectedness.

\subsection{A supporting curve}\label{subsec:supporting}
\begin{lemma}[A strictly convex supporting curve]\label{lem:contact}
Let $\mathcal G$, $O$ and $M_0$ be as in \S\ref{subsec:observations}, and let $K\subset O$ be nonempty and closed in $M_0$. There exist a point $q\in K$, a neighborhood $U\subset O$ of $q$ and a domain $\Omega\subset U$ such that
\[
    q\in\partial\Omega,\qquad K\cap U\subset\overline\Omega.
\]
The boundary $\Sigma=\partial\Omega\cap U$ is smooth and strictly convex at $q$, and a ray $\gamma_0\in\mathcal G$ is tangent to $\Sigma$ at $q$.
\end{lemma}

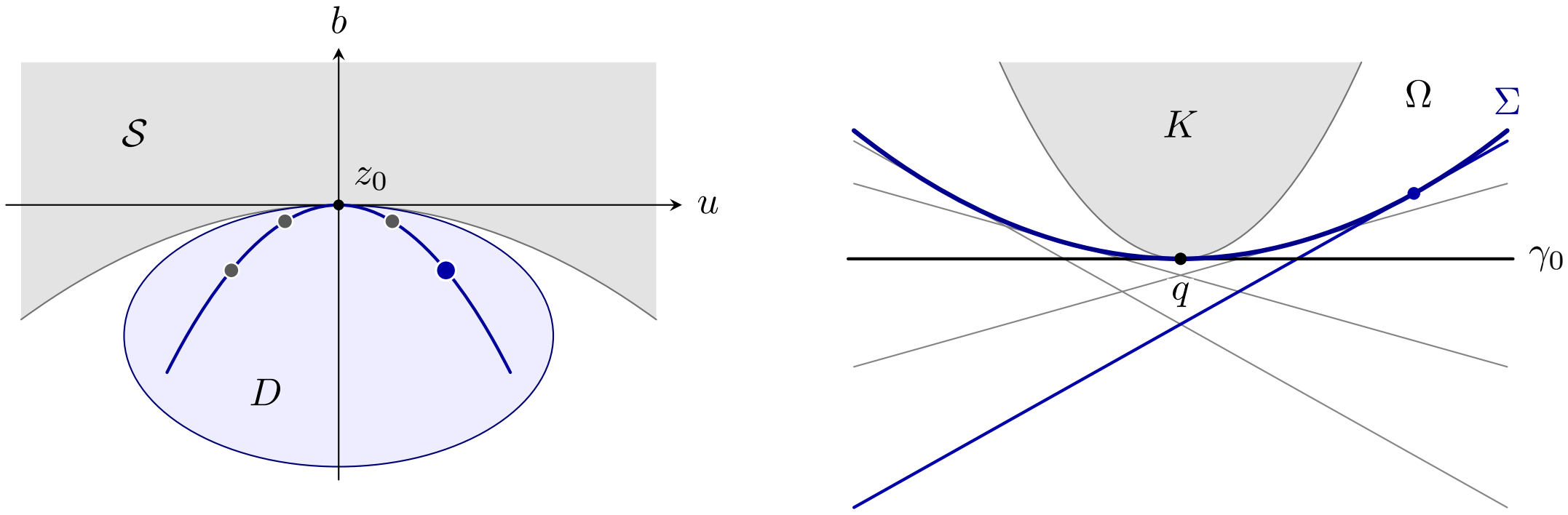
\begin{figure}[!ht]
\centering
\begin{tikzpicture}[font=\small,>=stealth,line cap=round]
  \begin{scope}[x=1.95cm,y=1.19cm]
    \fill[black!11] (-1.48,1.09) -- (-1.48,-.87616)
        parabola bend (0,0) (1.48,-.87616) -- (1.48,1.09) -- cycle;
    \draw[black!55] (-1.48,-.87616) parabola bend (0,0) (1.48,-.87616);
    \filldraw[fill=blue!7,draw=blue!45!black,thin]
        (0,-1) ellipse [x radius=1,y radius=1];
    \draw[->] (-1.55,0)--(1.6,0) node[right] {$u$};
    \draw[->] (0,-2.1)--(0,1.2) node[above] {$b$};
    \draw[blue!60!black,thick] (-.8,-1.28) parabola bend (0,0) (.8,-1.28);
    \foreach \u in {-.5,-.25,.25}
        \filldraw[fill=black!65,draw=white,line width=.5pt]
            (\u,{-2*\u*\u}) circle (2pt);
    \filldraw[fill=blue!65!black,draw=white,line width=.6pt]
        (.5,-.5) circle (2.6pt);
    \fill (0,0) circle (1.4pt) node[above right] {$z_0$};
    \node at (-.95,.55) {$\mathcal S$};
    \node at (-.34,-1.43) {$D$};
  \end{scope}
  \begin{scope}[shift={(7.65,-.49)},x=1.06cm,y=1.19cm]
    \fill[black!11] (-1.55,1.50156) parabola bend (0,0) (1.55,1.50156)--cycle;
    \draw[black!55] (-1.55,1.50156) parabola bend (0,0) (1.55,1.50156);
    \foreach \u in {-.5,-.25,.25}
      \draw[black!48] (-2.8,{-2.8*\u-2*\u*\u})--(2.8,{2.8*\u-2*\u*\u});
    \draw[blue!65!black,thick] (-2.8,-1.9)--(2.8,.9);
    \draw[thick] (-2.85,0)--(2.85,0) node[right] {$\gamma_0$};
    \draw[very thick,blue!55!black] (-2.8,.98) parabola bend (0,0) (2.8,.98)
        node[above] {$\Sigma$};
    \fill (0,0) circle (1.6pt) node[below=5pt,fill=white,inner sep=1pt] {$q$};
    \fill[blue!65!black] (2,.5) circle (1.65pt);
    \node at (0,1.03) {$K$};
    \node at (2.04,1.26) {$\Omega$};
  \end{scope}
\end{tikzpicture}
\caption{The construction in the plane. On the left $D$ touches the set $\mathcal S$ of rays meeting $K$ at $z_0$. On the right the corresponding ray $\gamma_0$ touches $K$ at $q$. The domain $\Omega$ lies above $\Sigma$. The points on $b=-2u^2$ give lines tangent to $\Sigma$, here $y=x^2/8$. The blue point on the left labels the blue line on the right.}
\label{fig:contact}
\end{figure}

\begin{proof}
Take a ray in $\mathcal G$ meeting $K$. Deform it within $\mathcal G$ until it misses $K$. This is possible since the chords shrink to a point of $A$ and $K$ is closed in $M_0$ and disjoint from $A$. The set $\mathcal S$ of rays in $\mathcal G$ meeting $K$ is relatively closed. Indeed, parametrize each ray on $[0,1]$ by dividing travel time by its length. The rays depend continuously on their incoming labels by transversality. Passing to a convergent subsequence of the contact parameters gives a contact on the limiting ray, necessarily away from its endpoints.

In a coordinate chart in $\mathcal G$ about a relative boundary point of $\mathcal S$, take an open disc $D$ disjoint from $\mathcal S$ whose boundary meets $\mathcal S$ at $z_0$. To do this, choose a nearby center outside $\mathcal S$ and take its distance to $\mathcal S$ in a smaller closed chart ball, with the center close enough that the nearest point is interior.

Let $\gamma_0$ have label $z_0$. Choose any contact $q$ with $K$ and take Fermi coordinates $(x,y)$ about this short piece of $\gamma_0$, with $q=(0,0)$ and $\gamma_0$ given by $y=0$. Write nearby geodesics as
\[
   y=H(x,u,b),\qquad H(0,u,b)=b,\qquad H_x(0,u,b)=u .
\]
The slope $u$ and height $b$ are local coordinates on the space of rays. Indeed, we pass between two transverse sections of the flow in $SM$, following the chosen branch even at a self-intersection. Conjugate points do not affect this change of coordinates. Varying $u$ rotates the ray about $q$, while varying $b$ at $u=0$ displaces it along the normal with parallel initial direction. The two normal Jacobi fields along $\gamma_0$ have initial data $(0,1)$ and $(1,0)$ in a parallel frame. Their Wronskian is constant and nonzero, even where one of them vanishes.

All rays with $b=0$ pass through $q$, so the boundary of the image of $D$ is tangent to $b=0$ at the origin. Choosing the sign of $y$, its smooth boundary therefore gives, locally,
\[
                     b<-Cu^2\quad\Longrightarrow\quad
                     \text{the ray misses }K
\]
for some $C>0$. Thus we can rotate the ray through a small angle and compensate by a displacement of only second order (Figure~\ref{fig:contact}).

In the plane, the lines $y=ux-2Cu^2$ have envelope $y=x^2/(8C)$. At each $x$ it suffices to select one of these lines so that its height is a positive multiple of $x^2$. This suggests taking $u=\eps x$ also in the curved case. Draw $\Sigma$ by setting
\[
   y=h(x):=H(x,\eps x,-2C\eps^2x^2).
\]
Since $H(x,0,0)=0$ and $H_{xu}(0,0,0)=1$, we have
\[
   h(0)=h'(0)=0,\qquad h''(0)=2\eps-4C\eps^2>0
\]
for small $\eps>0$. At fixed $x$, decreasing $b$ fills the region just below this graph since $H_b>0$ near the origin. All these rays miss $K$. Thus in a sufficiently small neighborhood $U$ of $q$ we may take $\Omega=\{(x,y)\in U:y>h(x)\}$. Then $K\cap U\subset\overline\Omega$, and $\partial\Omega$ is strictly convex at $q$ since the tangent geodesic $y=0$ lies outside $\overline\Omega$ to second order.
\end{proof}

Paternain \cite[\S 2, Theorem~2.1]{Paternain26} also uses an exterior ball in the space of oriented geodesics. In the simple case he uses the absence of conjugate points to isolate a single contact on the lifted geodesic. Here $\gamma_0$ may meet $K$ several times. We can construct $\Sigma$ at any one of these contacts.

We use two observations in both continuation arguments. First, all sufficiently short chords of $\Sigma$ near $q$ extend to observed rays. Indeed, both orientations of $\gamma_0$ belong to the open family $\mathcal G$, and the short chords approach tangency.

Second, every unit vector based in $\Omega$ sufficiently close to $q$ reaches $\Sigma$ locally in one time direction. Let $r$ be the signed distance to $\Sigma$, positive in $\Omega$. By strict convexity, $\nabla^2r$ is negative definite on $T\Sigma$ and, since $|\nabla r|=1$, it annihilates the normal. Thus for $C>0$ the defining function $\rho=r-Cr^2$ has negative definite Hessian $\nabla^2r-2C\,dr\otimes dr$ on $\Sigma$. Shrinking $U$, we have $\nabla^2\rho\le-\delta g$ for some $\delta>0$. Choosing the time direction for which $\dot\rho\le0$ initially, we have $\ddot\rho\le-\delta$ along the unit-speed geodesic, so it reaches $\Sigma$ within time $\sqrt{2\rho/\delta}$. The same observation applies at the true boundary.

\smallskip
\noindent\emph{An alternative for full data.}
A compact connected nontrapping surface with strictly convex boundary is a disc. Indeed, a nontrivial free homotopy class would contain a length minimizing closed curve, necessarily an interior geodesic by strict convexity. By Paternain, Salo, Uhlmann and Zhou \cite[Lemma~2.2]{paternain2016geodesic}, such a surface admits a smooth strictly convex function $r$. For full data we could therefore maximize $r$ on the compact set $K$ and take a level curve through a maximum point $q$. If $dr(q)\ne0$, the sublevel set is strictly convex there and contains $K$. If $dr(q)=0$, then $q$ is a strict local minimum of $r$, hence isolated in $K$, and any small strictly convex arc through $q$ will do. The advantage of Lemma~\ref{lem:contact} for partial data is that it also selects an observed tangent ray. For continuation by a convex foliation in higher dimensions see \cite{SUV_anisotropic}.

\subsection{Continuation of the solution of the transport equation}
\begin{proof}[Proof of Theorem~\ref{thm:continuation}]
Write $\varphi_t$ for the geodesic flow and $\ell(z)$ for the return time. On the unit bundle over $M^\circ$ put
\[
 W(\varphi_t z)=\int_0^t \widehat f(\varphi_s z)\dd s
              =-\int_t^{\ell(z)}\widehat f(\varphi_s z)\dd s ,
\]
where $\widehat f=f$ for functions. Thus $W$ solves the transport equation $G_gW=\widehat f$ and vanishes at both endpoints. For $L^1$ functions these identities hold along almost every ray, with $W$ locally integrable by flow coordinates and absolutely continuous along those rays.

We continue the property that $W=0$ for functions and $W=\widehat k$ for tensors, with $k$ smooth of rank $m-1$. We require this on all directions over an open set of points, almost everywhere in the scalar case. It holds locally near $\partial M$ by Theorems~\ref{thm:local} and~\ref{thm:tensors}. Indeed, integrate from the nearby endpoint given by the preceding observation, using $k|_{\partial M}=0$ for tensors.

Let $K$ be the set of interior points where this property fails to hold locally. It is compact by the boundary argument. If $K$ is nonempty, let $q$, $\Omega$ and $\Sigma$ be as in Lemma~\ref{lem:contact}. In the tensor case, near $q$ choose $m$ smooth direction fields with distinct slopes and interpolate the values of $W$ in them by a homogeneous polynomial $\widehat k_0$ of degree $m-1$. This is possible since $W$ is smooth for smooth $f$ by transverse entry. In $U\setminus\overline\Omega$ the polynomial agrees with $W$ in every direction by uniqueness of interpolation. For functions take the polynomial to be zero.

Thus $Z=W-\widehat k_0$ vanishes on the exterior and
\[
             G_g Z=\widehat f-\widehat{\mathrm{d}^s k_0},
\]
with the correction omitted for functions. Extend a short chord of $\Sigma$ a little beyond each end into the exterior. Since $Z$ vanishes there, the integral of the right hand side over the chord is zero. For functions this holds on almost every chord by absolute continuity and Fubini, since local and original ray labels are related by a local diffeomorphism. This step isolates the short segment even if the full ray meets $K$ elsewhere.

In $\Omega$ near $q$, the local theorems now give $f=0$ for functions and $f-\mathrm{d}^s k_0=\mathrm{d}^s k_1$ with $k_1|_\Sigma=0$ for tensors. Integrating from $\Sigma$ in the available time direction gives $Z=0$ or $Z=\widehat k_1$, respectively, over $\Omega$ sufficiently close to $q$. In the tensor case $Z$ vanishes on the interpolating directions by construction, so $k_1=0$ there. Thus $k_0$ itself works across $\Sigma$, contradicting $q\in K$ in either case.

Finally, the local tensors agree on overlaps since a polynomial of fixed homogeneous degree is determined by its values on the unit circle. Thus $G_gW=\widehat f$ gives $f=\mathrm{d}^s k$ on $M$ for tensors and $f=0$ almost everywhere for functions.
\end{proof}

\subsection{Continuation of the isometry}
\begin{proof}[Proof of Theorem~\ref{thm:globalrigidity}]
We now represent the scattering relation $\mathcal S_g$ in tangential covectors, identifying each incoming or outgoing unit vector $v$ with the restriction of $g(v,\cdot)$ to the boundary tangent space. Let $\lambda$ be the canonical one-form on $T^*\partial M$. By first variation, $d\ell=\mathcal S_g^*\lambda-\lambda$. Thus the difference of the travel times is constant as we rotate the initial vector towards tangency. Both times tend to zero, so they agree.

We now use the equal-time map $\kappa$ introduced in the remark at the end of Section~\ref{sec:rigidity}, identifying unit covectors with unit vectors by the respective metrics. We can define $\kappa$ along every ray before we know that the local isometry extends to the interior. The question is whether the point paired with $q$ is independent of the ray through $q$. Denote the paired incoming vector by $\widetilde z$ and the set of interior states along the paired rays by $\widetilde N$. Then
\[
   \kappa:S(M^\circ)\longrightarrow\widetilde N,\qquad
   \kappa(\varphi_t z)=\widetilde\varphi_t\widetilde z,\qquad
   0<t<\ell(z).
\]
It is a diffeomorphism by the entry coordinates. We can equally start at the common exit and run backwards. Near each boundary point, Theorem~\ref{thm:rigidity} gives a local isometry whose differential agrees with $\kappa$ on all directions, by using the nearby endpoint as above.

Let $K$ be the closure of the set of interior points $q$ where $\widetilde\pi\kappa(q,v)$ depends on $v\in S_qM$, with $\widetilde\pi$ the target projection. Thus $K$ is compact in $M^\circ$. Off $K$ the common value $F(q)$ is smooth by choosing a local unit vector field. Differentiating along the flow gives $\kappa(q,v)=(F(q),dF_qv)$. Hence $F$ is a local isometry, since $dF_q$ preserves the length of every unit vector.

Suppose $K\ne\varnothing$ and let $q$, $\Omega$ and $\Sigma$ be as in Lemma~\ref{lem:contact}. Near $q$ extend $F$ from $U\setminus\overline\Omega$ by the formula $F(x)=\widetilde\pi\kappa(x,V(x))$ for one smooth unit field $V$. By continuity $\kappa$ agrees with the differential of $F$ on all directions over $\Sigma$. Also $F^*\widetilde g$ and $g$ agree to all orders there. Thus $F$ is a local diffeomorphism and, after shrinking $U$, the domain $\widetilde\Omega=F(\Omega)$ has strictly convex boundary $\widetilde\Sigma=F(\Sigma)$ near $F(q)$.

Consider a short chord of $\Sigma$ from $x$ to $y$ near $q$. Since $\kappa$ intertwines the flows, the paired segment runs from $F(x)$ to $F(y)$ in the same time, with both endpoint velocities given by $dF$. For sufficiently short chords the entire paired segment stays in the neighborhood where $\widetilde\Sigma$ has a strictly concave defining function, positive in $\widetilde\Omega$, as in \S\ref{subsec:supporting}. Along this segment the defining function vanishes at both ends and hence is positive in between. Thus $F(y)$ is the first return to $\widetilde\Sigma$.

The local lens data therefore agree near tangency. By Theorem~\ref{thm:rigidity} there is a local isometry from $\Omega$ to $\widetilde\Omega$ near $q$ agreeing with $F$ on $\Sigma$. Their differentials agree there as well since both map the inward unit normal to the inward unit normal. Every unit vector based in $\Omega$ sufficiently close to $q$ reaches $\Sigma$ locally in one time direction. Following the flows back from that intersection shows that $\kappa$ is the differential of this isometry there, contradicting $q\in K$.

We have obtained a local isometry $F:M\to\widetilde M$ fixing the boundary. If two interior points had the same image, their unit circles would both map onto the same unit circle under $\kappa$, contradicting injectivity. The image of $F$ is relatively open and compact, hence all of $\widetilde M$ by connectedness.
\end{proof}

\subsection{Partial data}\label{subsec:partial}
\begin{proof}[Proof of Theorems~\ref{thm:partial} and~\ref{thm:partialrigidity}]
Write $N$ for the set of interior unit tangent vectors along rays of $\mathcal G$. By flow coordinates $N$ is open, as is its projection $O$. The short chords give a collar locally along $A$. We use $W$ and $\kappa$ only on $N$. In the latter case the travel times agree along each deformation since the difference is constant and tends to zero as the chord shrinks. Both constructions still allow us to work from either endpoint.

Define the failure sets as before, testing only directions in $N_q=N\cap S_qM$ over $q\in O$, and take their closures in $M_0$. The local results near $A$ show that each such closure $K$ is disjoint from $A$. Thus $K\subset O$ is closed in $M_0$, even though it may accumulate at $\partial M\setminus A$. If $K$ is nonempty, Lemma~\ref{lem:contact} applies.

At the resulting contact $q$, the short chords of $\Sigma$ near $q$ extend to observed rays by \S\ref{subsec:supporting}. Since $N$ is open, we can choose the $m$ interpolating direction fields in the tensor case and the field $V$ in the rigidity argument to take values in $N$ throughout a neighborhood of $q$. An open interval of directions suffices both to determine a homogeneous polynomial and to check that $dF$ preserves lengths, since the squared length is quadratic. When we follow any nearby state in $N$ back or forward to $\Sigma$, we stay on the same observed ray. Thus both continuation arguments apply.

Finally, the paired rays form an open family closed under reversal and containing all sufficiently short chords near each point of $A$. Indeed, the incoming labels near tangency are common to both metrics. As a chord shrinks to a point of $A$, its incoming label approaches tangency there. By strict convexity of $\partial\widetilde M$ along $A$, the paired chord shrinks to the same point. The argument uses strict boundary convexity only along $A$. Applying it to $\kappa^{-1}$ gives the inverse of $F$, since the two maps on unit vectors are inverse on the observed directions.
\end{proof}

\appendix
\section{A local right inverse for the angular mean}\label{app:means}

\begin{proof}[Proof of Lemma~\ref{lem:means}]
We return to the rescaled metric $g=e^{2\sigma}|dz|^2$ of Section~\ref{sec:cap}, where $\sigma=\sigma_\eps$. For fixed $R>5$, $\sigma\to0$ in $C^\infty(\overline D_{10R})$ as $\eps\to0$. For $z\in D_2$ let $\gamma_{z,\varphi}$ be the geodesic through $z$ in direction $e^{\i\varphi}$, parametrized by Euclidean arclength. As $\eps\to0$, $\gamma_{z,\varphi}(l)\to z+l e^{\i\varphi}$ in $C^\infty(\overline D_2\times S^1\times[-4R,4R])$. In particular, the endpoints lie outside $D_{3R}$ for small $\eps$. Since $|\dot\gamma|=1$ and $\ddot\gamma=o(1)$ uniformly as $\eps\to0$ for fixed $R$, we have
\[
    (|\gamma|^2)''=2+2\gamma\cdot\ddot\gamma=2+o(1)>1.
\]
By strict convexity of $|\gamma|^2$, the intersection of each such geodesic segment with any disc centered at the origin is connected.

We seek $H$ in the form $H=\mathcal X a$, where $a\in H^6(\R^2)$ is an auxiliary function supported in $D_{2R}$. Set
\[
    \mathcal X a(z,\varphi)=\int_{-4R}^{4R} a(\gamma_{z,\varphi}(l))\dd l.
\]
The integral covers the entire part of the ray meeting the support, so $\mathcal X a$ is an even first integral. Denote by $N$ the operator which assigns to $a$ the angular mean of $\mathcal X a$,
\[
    Na(z)=\langle\mathcal X a\rangle(z)
    =\frac{1}{2\pi}\int_0^{2\pi}\mathcal X a(z,\varphi)\dd\varphi.
\]
To prescribe the angular mean of $H$ it suffices to solve $Na=\psi$ in $D_1$.

The operator $N$ is a weighted normal operator. The weight comes from our choice of Euclidean arclength $l$. Indeed, the geodesic X-ray transform $X_g$ on $D_{3R}$ uses Riemannian arclength $\dd\ell_g=e^\sigma\dd l$, so $\mathcal X a=X_g(e^{-\sigma}a)$ on each ray through $D_2$. With Riemannian volume on $D_{3R}$ and the standard flux measure on oriented geodesics, $X_g^*$ integrates over the unit circle at each point. Thus
\[
    Na=\frac{1}{2\pi}X_g^*X_g(e^{-\sigma}a)\quad\text{on }D_2.
\]
We use Euclidean arclength so that the leading singularity of the kernel of $N$ agrees exactly with that of its Euclidean counterpart.

We construct a local right inverse of $N$ by perturbing the explicit inverse of the Euclidean normal operator. This inverse is nonlocal, so even for compactly supported data its output need not have compact support. We therefore cut off the output outside $D_R$, making it vanish before reaching $\partial D_{2R}$. We first choose $R$ large to make the truncation error small on $D_2$. Keeping $R$ fixed, we then choose $\eps$ small to make the metric perturbation small. Indeed, $D_{10R}$ corresponds to $|w|<10R\eps$ in the original coordinates. We remove both errors by a Neumann series.

\smallskip
\noindent\textit{The kernel of $N$.}
Let $N_0$ be the Euclidean counterpart of $N$, obtained by averaging integrals over straight lines through $z$. With our normalization, $N_0$ is convolution on $\R^2$ with $1/(\pi|z|)$, see \cite[Proposition~II.2.3]{SU-GSM256} and \cite{Helgason-Radon}. For $N$ we use the polar coordinate representation of the normal operator in \cite[(32)--(36)]{FSU} and \cite[proof of Theorem~VII.1.4 and Remark~VII.1.5]{SU-GSM256}. Reversal doubles the positive half of the integral defining $N$. Write $y=\gamma_{z,\varphi}(l)=z+r\omega$ for $l>0$. For fixed $R$, the change of variables $(l,\varphi)\mapsto(r,\arg\omega)$ converges in $C^\infty$ to the identity as $\eps\to0$, since $(\gamma_{z,\varphi}(l)-z)/l$ extends smoothly to $l=0$ with value $e^{\i\varphi}$. In particular, $\partial_l r>1/2$ and $r(4R,\varphi)>3R$ for small $\eps$. We can therefore solve for $l$ at each fixed $r\le3R$. The resulting map $\varphi\mapsto\arg\omega$ is $C^1$-close to the identity and hence a diffeomorphism of the circle. We obtain the kernel relative to $\dd y$,
\[
    N(z,y)=\frac{j(z,r,\omega)}{\pi r},\qquad
    j=\left|\det\frac{\partial(l,\varphi)}{\partial(r,\arg\omega)}\right|.
\]
It follows that $j\to1$ in $C^\infty$ for $0\le r\le3R$. Moreover, Euclidean unit speed gives $j(z,0,\omega)=1$ for every $\eps$. Hence
\[
    N(z,y)=\frac1{\pi r}+k(z,r,\omega),\qquad
    k=\frac{j-1}{\pi r}\longrightarrow0
\]
in $C^\infty$ in $(z,r,\omega)$, including at $r=0$, as $\eps\to0$.

The cancellation of the leading singularities simplifies the perturbation argument of \cite[proof of Proposition~4]{FSU}. We give the details for the Sobolev estimate needed here. For fixed $R$, as $\eps\to0$,
\[
    \|(N-N_0)a\|_{H^7(D_2)}\le o(1)\|a\|_{H^6(\R^2)} .
\]
Indeed, first differentiate up to six times at fixed $w=y-z$, so the derivatives fall on $a(z+w)$ and on the first argument of $k$. For the last derivative return to $y$ as integration variable. Only the kernel is differentiated, with bound $o(1)(1+r^{-1})$ from the angular derivative. This is integrable for $r<3R$. There is no boundary term at $r=0$ since the kernel before this last derivative is bounded. Young's inequality gives the estimate, first for smooth $a$ and then by density.

\smallskip
\noindent\textit{Construction of a local right inverse.}
With the convention $\widehat a(\xi)=\int_{\R^2} e^{-\i z\cdot\xi}a(z)\dd z$, the Euclidean normal operator $N_0$ has Fourier multiplier $2/|\xi|$, see \cite[Theorem~II.2.4]{SU-GSM256} and \cite{Helgason-Radon}. Put $P=|D|/2$, so $N_0P=1$. Fix $\alpha\in C_0^\infty(D_2)$ equal to one on $D_1$ and set $\chi(z)=\alpha(z/R)$. Thus $\chi=1$ on $D_R$ and $\chi$ is supported in $D_{2R}$. On $H^7(\R^2)$ functions supported in $\overline D_2$ set
\[
    T=\alpha(N\chi P-1)
      =\alpha(N-N_0)\chi P-\alpha N_0(1-\chi)P .
\]
The last term is $O(R^{-2})$ in operator norm. Indeed, $P=-\Delta N_0/4$ has kernel $O(|y|^{-3})$ off zero, so the composite kernel on $D_2\times D_2$ and its first seven output derivatives are bounded by $C\int_{|y|\ge R}|y|^{-4}\dd y$. The first term tends to zero for fixed $R$ since $P:H^7\to H^6$ is bounded. Thus $\|T\|\le CR^{-2}+\delta_R(\eps)$, where $C$ is independent of $R$ and $\delta_R(\eps)\to0$ for each fixed $R$. Choose $R$ so that $CR^{-2}<1/4$, then $\eps$ so that $\delta_R(\eps)<1/4$. Since $\|T\|<1/2$, the Neumann series for $(1+T)^{-1}$ converges. Given $\psi\in H^7(D_2)$ put
\[
    v=(1+T)^{-1}(\alpha\psi),\qquad a=\chi P v.
\]
On $D_1$ we have $Na=v+Tv=\psi$, and $\|a\|_{H^6}\le C_R\|\psi\|_{H^7(D_2)}$. Sobolev embedding and smooth dependence of the flow give $\|\mathcal X a\|_{C^4}\le C_R\|a\|_{H^6}$. Thus $H=\mathcal X a$ has the prescribed mean and satisfies the claimed estimate.
\end{proof}


\end{document}